\documentclass[11pt]{amsart}
\usepackage{amsmath,amssymb,latexsym,soul,cite,mathrsfs,amsfonts}
\usepackage{float}
\usepackage{xcolor}
\usepackage{color,enumitem,graphicx}
\usepackage{mathtools}
\usepackage[colorlinks=true,urlcolor=blue,
citecolor=blue,linkcolor=blue,linktocpage,pdfpagelabels,
bookmarksnumbered,bookmarksopen]{hyperref}
\usepackage[english]{babel}
\usepackage{comment}
\usepackage{frame}
\usepackage[left=1.9cm,right=1.9cm,top=2.0cm,bottom=2.0cm]{geometry}
\usepackage[hyperpageref]{backref}
\makeatletter
\providecommand\@dotsep{5}
\makeatother
\usepackage{verbatim}
\numberwithin{equation}{section}
\newtheorem{thm}{Theorem}[section]
\newtheorem{prop}[thm]{Proposition}
\newtheorem{lem}[thm]{Lemma}

\newtheorem{definition}{Definition}

\newcommand{\R}{\mathbb{R}}
\newcommand{\p}{p^*_{\mu}}
\newcommand{\D}{D^{1,p}(\R^N)}

\newcommand{\B}[2]{B_{H_0}(#1,#2)}            
\newcommand{\Bc}[2]{B^c_{H_0}(#1,#2)}         
\newcommand{\Sm}{S_{H,\mu}}  
\newcommand{\conv}[1]{\big(H_0^{-\mu}\ast #1\big)}
\title []{Existence and asymptotic behavior of solutions to critical Choquard equation involving the anisotropic $p$-Laplacian}
\author[Suman Kanungo]{Suman Kanungo}
\address[]{\newline\indent
	Department of Mathematics
	\newline\indent
	Indian Institute of Technology Bhilai
	\newline\indent
	491002, Durg, Chhattisgarh, India}
\email{\href{sumankau@iitbhilai.ac.in}{sumankau@iitbhilai.ac.in}}

\author[Pawan Kumar Mishra]{Pawan Kumar Mishra}
\address[]{\newline\indent
	Department of Mathematics
	\newline\indent
	Indian Institute of Technology Bhilai
	\newline\indent
	491002, Durg, Chhattisgarh, India}
\email{\href{pawan@iitbhilai.ac.in}{pawan@iitbhilai.ac.in}}

\begin{document}
	\begin{abstract}
	In this article, we investigate the critical Choquard equation involving the anisotropic $p$-Laplacian
	\[
	-\Delta_p^H u
	=
	\left(\int_{\mathbb{R}^N}
	\frac{|u(y)|^{p_\mu^*}}{[H_0(x-y)]^\mu}dy\right)
	|u|^{p_\mu^*-2}u
	\quad\text{in }\mathbb{R}^N,
	\]
	where $1<p<N$, $0<\mu<N$, and $\mu \le 2p$. Here, $\Delta_p^H$ denotes the anisotropic $p$-Laplacian associated with a Finsler norm $H$, $H_0$ its dual norm, and $p_\mu^*=\frac{p(2N-\mu)}{2(N-p)}$
	is the critical exponent corresponding to the anisotropic Hardy-Littlewood-Sobolev inequality. We establish the existence of extremals for the associated critical problem by employing Lions' concentration-compactness principle, which allows us to overcome the loss of compactness caused by the critical nonlocal term. As the extremals are not known explicitly, we then derive the sharp decay rate at infinity of every positive solution, together with the corresponding estimates for its gradient, by combining a De Giorgi-Moser iteration with a comparison principle in exterior domains. Finally, we apply these results to study a class of nonlocal Br\'ezis-Nirenberg type problems involving the anisotropic $p$-Laplacian.
	\end{abstract}
	\maketitle
	
\section{Introduction}
  Let $N \ge 3$ and $1<p<N$. We are concerned with the critical $p$-Laplace equation 
  \begin{equation} \label{1.1}
  	\left\{
  	\begin{aligned}
  		&-\Delta_p u = |u|^{p^*-2}u
  		\quad &&\text{in }\mathbb{R}^N,\\
  		& u\in  D^{1,p}(\R^N),
  	\end{aligned}
  	\right.
  \end{equation}
  where $\Delta_p u=\operatorname{div}(|\nabla u|^{p-2}\nabla u)$, $D^{1,p}(\mathbb{R}^N)$ denotes the completion of $C_0^\infty(\mathbb{R}^N)$ with respect to the norm
  $\|\nabla u\|_{L^p(\mathbb{R}^N)}
  =\left(\int_{\mathbb{R}^N}|\nabla u|^p dx\right)^{1/p},$
  and $p^* = \frac{Np}{N-p}$ is the critical exponent for the Sobolev embedding. An important aspect of problem \eqref{1.1} is the explicit description of its positive solutions. This question was first addressed in the semilinear case $p=2$, through the works of Gidas, Ni and Nirenberg \cite{Gidas} and Caffarelli, Gidas and Spruck \cite{Caffarelli}. The corresponding result for the quasilinear case $1<p<N$ was later obtained by V\'etois \cite{Vetois} and Sciunzi \cite{Sciunzi}. Their classification shows that the entire family of positive solutions of \eqref{1.1} are exactly the functions
  \[
  U_{\tau,x_0}(x) = \left(
  \frac{ \left( N^{1/p} \left( \frac{N-p}{p-1}\right)^{(p-1)/p}\right)\tau^{1/(p-1)}}
  {\tau^{p/(p-1)}+|x-x_0|^{p/(p-1)}}
  \right)^{(N-p)/p},
  \]
  for suitable parameters $\tau>0$ and $x_0\in\mathbb{R}^N$. These classification results are obtained using the method of moving planes, for which a precise control of the decay of solutions and of their gradients at infinity plays an essential role. A fundamental inequality associated with \eqref{1.1} is the Sobolev inequality
  \[
  S_p\left(\int_{\mathbb{R}^N}|u|^{p^*}dx\right)^{\frac{p}{p^*}}
  \leq
  \int_{\mathbb{R}^N}|\nabla u|^p dx,
  \qquad u\in D^{1,p}(\mathbb{R}^N),
  \]
  where $S_p$ is the optimal Sobolev constant, and the functions $U_{\tau,x_0}$ are precisely the extremals of this inequality. Related asymptotic results have also been obtained for quasilinear elliptic equations. In particular, Xiang \cite{Xiang} established optimal estimates for the asymptotic behavior of weak solutions near the origin and at infinity for $p$-Laplace equations with a Hardy potential and a critical nonlinearity. More recently, Dai, Li and Liu \cite{Dai} obtained sharp asymptotic estimates for positive solutions and their gradients for a class of nonlocal critical equations involving the $p$-Laplacian. They also proved the radial symmetry and monotonicity of nontrivial nonnegative solutions by the method of moving planes.
  
  These developments naturally motivate the study of critical problems involving anisotropic differential operators. In this direction, Ciraolo, Figalli and Roncoroni \cite{Ciraolo} obtained a complete description of the positive solutions to critical anisotropic $p$-Laplace equations in convex cones $\Sigma$. Their general framework includes the whole space case $\Sigma=\mathbb R^N$, for which the problem reduces to
  \[
  \left\{
  \begin{aligned}
  	-\Delta_p^H u &= u^{p^*-1}
  	&&\text{in }\mathbb R^N,\\
  	u&>0
  	&&\text{in }\mathbb R^N,\\
  	u&\in D^{1,p}(\mathbb R^N),
  \end{aligned}
  \right.
  \]
  where $\Delta_p^H u =
  \operatorname{div}\bigl(H^{p-1}(\nabla u)\nabla H(\nabla u)\bigr)$
  denotes the anisotropic $p$-Laplacian associated with a norm $H$, whose properties are recalled in Section \ref{sec2}. Their approach differs from the classical method of moving planes, which cannot be directly applied in the anisotropic setting because the required invariance properties are no longer available. In the same framework, the authors established the sharp Sobolev inequality
  \begin{equation} \label{1.3}
  S_{H}
  \left(\int_{\R^N}|u|^{p^*}dx\right)^{\frac{p}{p^*}}
  \leq
  \int_{\R^N}H^p(\nabla u)dx,
  \qquad u\in D^{1,p}(\R^N),
  \end{equation}
  where $S_{H}$ denotes the optimal Sobolev constant associated with the norm $H$. They also characterized the functions attaining equality in \eqref{1.3}. These extremal functions are given by
  \[
  U^H_{\tau,x_0}(x) = \left(\frac{\tau^{1/(p-1)} \left[N^{1/p}
  	\left(\frac{N-p}{p-1}\right)^{(p-1)/p}\right] }{
  	\tau^{p/(p-1)}+ H_0(x-x_0)^{p/(p-1)}}
  \right)^{(N-p)/p},
  \]
  where $\tau >0$, $x_0\in\mathbb R^N$, and $H_0$ is the dual norm of $H$, defined by
  \[
  H_0(\zeta) = \sup_{\{ \xi\in\mathbb R^N: H(\xi) \le 1 \}}
  \langle \zeta, \xi \rangle.
  \]
  Further contributions in the anisotropic setting include the work of Esposito, Montoro, Sciunzi and Vuono \cite{Esposito}, who established sharp asymptotic estimates for solutions of critical anisotropic equations with a Hardy potential. For other recent developments in this direction, we refer to \cite{Biagi, Madeira} and the references therein.
  
  On the other hand, nonlocal equations of Choquard type have attracted considerable attention. The Choquard equation
  $-\Delta u+u=\big(|x|^{-\mu}\ast|u|^{r}\big)|u|^{r-2}u$ in $\R^N$
  originates from Pekar's description of the polaron \cite{Pekar} and was later used by Choquard to model a one-component plasma. Lieb \cite{Lieb} proved the existence and uniqueness of ground states for $N=3$, $\mu=1$, $r=2$, and Lions \cite{Lions} obtained infinitely many radial solutions; see \cite{Ackermann, Moroz, Moroz2, Moroz3} and the references therein for existence, regularity and decay properties. The critical case is governed by the Hardy-Littlewood-Sobolev inequality. In this direction, Gao and Yang \cite{Gao} studied a nonlocal analogue of the Br\'ezis-Nirenberg problem \cite{Brezis}, and Mukherjee and Sreenadh \cite{Mukherjee} treated the fractional case.
  Motivated by these developments, the aim of this paper is to investigate the critical anisotropic Choquard equation
  \begin{equation}\label{1.2}
  	\left\{
  	\begin{aligned}
  		-\Delta_p^H u
  		&=
  		\left(\int_{\mathbb R^N}
  		\frac{|u(y)|^{p_\mu^*}}{H_0(x-y)^\mu}dy\right)
  		|u|^{p_\mu^*-2}u
  		&&\text{in }\mathbb R^N,\\
  		u&\in D^{1,p}(\mathbb R^N),
  	\end{aligned}
  	\right.
  \end{equation}
  where $0<\mu<N$, with $\mu\leq 2p$, and $p_\mu^*=\frac{p(2N-\mu)}{2(N-p)}$
  is the critical exponent corresponding to the anisotropic Hardy-Littlewood-Sobolev inequality.
  \begin{definition}
  	A function $u\in \D$ is called a weak solution of \eqref{1.2} if
  	\[
  	\int_{\mathbb R^N} H^{p-1}(\nabla u)
  	\langle \nabla H(\nabla u), \nabla\varphi \rangle dx= \int_{\mathbb R^N} \left(\int_{\mathbb R^N}
  	\frac{|u(y)|^{p_\mu^*}}{H_0(x-y)^\mu}dy\right)
  	|u(x)|^{p_\mu^*-2}u(x)\varphi(x)dx,
  	\]
  	for every $\varphi\in C_0^\infty(\mathbb R^N)$.
  \end{definition}
By \eqref{equiv0}, $H_0(x-y)^{-\mu}\le C_2^{\mu}|x-y|^{-\mu}$. Hence Proposition~\ref{Hardy} follows from the classical Hardy-Littlewood-Sobolev inequality \cite{Hardy1, Hardy2, Hardy3, Sobolev}; see also \cite{Das}.
	\begin{prop}[Anisotropic HLS inequality] 
		\label{Hardy}
		Let $s, r > 1$ and $0 < \mu < N$ with $\frac{1}{s} + \frac{\mu}{N} + \frac{1}{r} = 2$. Let $f \in L^{s}(\R^N)$ and $h \in L^{r}(\R^N)$. There exists a positive constant $C_{s,N, \mu, r}$, independent of $f, h$ such that
		\begin{equation} \nonumber
			\int_{\R^N} \int_{\R^N} \frac{f(x)h(y)}{H_0(x-y)^{\mu}}dx dy\leq C_{s,N, \mu, r}\|f\|_{L^s(\R^N)}\|h\|_{L^r(\R^N)}. 
		\end{equation}
	\end{prop}
	Taking $f = h = |u|^{t}$ and $s=r = \frac{2N}{2N-\mu}$ in Proposition \ref{Hardy} and using the Sobolev embedding $\D \hookrightarrow L^{p^*}(\R^N)$, we can deduce that the integral
	\begin{align}
		\int_{\R^N} \int_{\R^N} \frac{|u(x)|^{t} |u(y)|^{t}}{H_0(x-y)^\mu}dx dy  \nonumber
	\end{align}
	is well defined for every $u\in \D$ provided 
	\[      \frac{2N t}{2N-\mu} = \frac{pN}{N-p}    \ \text{ i.e. }  t = \frac{p(2N-\mu)}{2(N-p)}. \] 
	Hence, we assume that $\p = \frac{p(2N-\mu)}{2(N-p)}$ is the critical Hardy-Littlewood-Sobolev exponent.
	For any $u \in D^{1,p}(\R^N)$, the Proposition \ref{Hardy} and \eqref{1.3} give
	\begin{align*}
	 \int_{\R^N} \int_{\R^N} \frac{ |u(x)|^{\p} |u(y)|^{\p}}{H_0(x-y)^\mu} dx dy  
	 \leq  C_{N,\mu}  \|u\|_{L^{p^*}(\R^N)}^{2p^*_\mu}
	 \leq  C_{N,\mu}  S_{H}^{-2 \p /p} \|H(\nabla u) \|_{L^p(\R^N)}^{2p^*_\mu}.
	\end{align*}
	Consider the following minimizing problem 
	\begin{equation}
		\label{1.12}
		S_{H,\mu} : = \inf\left\{ \|H(\nabla u)\|_{L^p(\R^N)}^p: u\in D^{1,p}(\R^N), \int_{\R^N} \int_{\R^N} \frac{ |u(x)|^{\p} |u(y)|^{\p}}{H_0(x-y)^\mu} dx dy   = 1 \right\},
	\end{equation}
	so that $S_{H,\mu}>0$ and
	\begin{equation}\label{hls}
		S_{H,\mu} \left( \int_{\R^N} \int_{\R^N} \frac{ |u(x)|^{\p} |u(y)|^{\p}}{H_0(x-y)^\mu} dx dy \right)^{\frac{p}{2\p}}\le \int_{\R^N}H^p(\nabla u) dx \qquad\text{for all } u\in\D.
		\end{equation}
	Up to a multiplicative constant, minimizers of \eqref{1.12} are weak solutions of \eqref{1.2}; see \eqref{EL}.
	The main difficulty in the study of \eqref{1.12} arises from the lack of compactness at the critical exponent. In particular, minimizing sequences may lose compactness through translations or dilations. To overcome this difficulty, we use Lions' concentration-compactness principle \cite{Lions3}, which allows us to describe the possible loss of compactness of minimizing sequences. Our first main result is the following.
	\begin{thm}
		\label{thm1}
		Let $1<p<N$, $0<\mu<N$ with $\mu \le 2p$, and let $H$ be a norm satisfying the assumptions stated in Section \ref{sec2}. 
		Then every minimizing sequence $\{u_n\}$ for \eqref{1.12}, that is,
		\[
		\int_{\mathbb R^N} \int_{\mathbb R^N}
		\frac{|u_n(x)|^{p_\mu^*}|u_n(y)|^{p_\mu^*}}
		{H_0(x-y)^\mu}dxdy=1 \quad \text{ and } \quad \|H(\nabla u_n)\|_{L^p(\R^N)}^p\to S_{H,\mu},
		\]
		is relatively compact in $D^{1,p}(\mathbb R^N)$, up to translations and dilations. More precisely, there exist sequences $\{y_n\} \subset\mathbb R^N$ and $\{\sigma_n\}\subset(0,\infty)$ such that, after passing to a subsequence, the sequence
		\[
		\widetilde u_n(x)
		=\sigma_n^{\frac{N-p}{p}}
		u_n\left(\sigma_n x+ y_n\right)
		\]
		converges strongly in $D^{1,p}(\mathbb R^N)$. In particular, the infimum $S_{H,\mu}$ is attained.
	\end{thm}
	The proof of Theorem \ref{thm1} relies on the concentration-compactness principle of Lions \cite{Lions1, Lions3}. After excluding the vanishing and dichotomy, we establish strong convergence of a suitably translated and rescaled minimizing sequence in $D^{1,p}(\mathbb R^N)$, which yields the attainment of $S_{H,\mu}$. Unlike the Euclidean setting, the anisotropic problem is not invariant under rotations, so symmetric decreasing rearrangements are not available.
	
	Our second aim is to investigate the qualitative properties of positive weak solutions of \eqref{1.2}. Since no explicit form of the extremals of \eqref{hls} is available, a precise description of their behavior at infinity is needed. Such estimates play a fundamental role in the study of critical Choquard equations of Br\'ezis-Nirenberg type. To treat the nonlocal term and the anisotropic geometry simultaneously, we consider the more general equation
	\begin{equation} \label{1.5}
	-\Delta_p^Hu = V(x)|u|^{p-2}u
	\qquad \text{in } \mathbb R^N,
	\end{equation}
	where $0 \le V \in L^{\frac{N}{p}}(\R^N)$. A nonnegative solution of the Choquard equation \eqref{1.2} solves \eqref{1.5} with the particular choice
	\begin{equation} \label{V}
	V(x):= \left( \int_{\R^N} \frac{|u(y)|^{\p}}{H_0(x-y)^\mu} dy \right) |u(x)|^{\p-p}.
	\end{equation}
	For any $u \in D^{1,p}(\R^N)$ we have
	$ V \in L^{N/p}(\R^N)$. Indeed, by the anisotropic Hardy-Littlewood-Sobolev inequality and
	H\"older's inequality, we obtain
	\begin{align*}
		\|V\|_{L^{\frac{N}{p}}(\mathbb R^N)}
		&\leq
		\left\|
		\int_{\mathbb R^N}
		\frac{|u(y)|^{p_\mu^*}}{H_0(x-y)^\mu}dy
		\right\|_{L^{\frac{2N}{\mu}}(\mathbb R^N)}
		\|u\|_{L^{p^*}(\mathbb R^N)}^{p_\mu^*-p}\\
		&\leq C
		\|u\|_{L^{p^*}(\mathbb R^N)}^{2p_\mu^*-p}\\
		&\leq C
		\left(\int_{\mathbb R^N}H^p(\nabla u)dx\right)^{
			\frac{2p_\mu^*-p}{p}}.
	\end{align*}
	\begin{definition}
		A function $u\in D^{1,p}(\mathbb R^N)$ is called a weak solution of \eqref{1.5} if
		\[
		\int_{\mathbb R^N}
		H^{p-1}(\nabla u)
		\langle \nabla H(\nabla u) , \nabla\varphi \rangle dx=
		\int_{\mathbb R^N}
		V(x)|u|^{p-2}u\varphi dx
		\]
		for every $\varphi\in C_0^\infty(\mathbb R^N)$.
	\end{definition}
	For the local critical $p$-Laplace equation \eqref{1.1}, V\'etois \cite{Vetois} established preliminary decay estimates for positive weak solutions in $D^{1,p}(\mathbb R^N)$ by combining scaling arguments with the doubling lemma. More precisely, the author obtained $u(x)\leq C|x|^{-\frac{N-p}{p}}$ for $|x|$ large. Combining these preliminary estimates with scaling arguments, Harnack-type inequalities, regularity estimates and bounds for the weak Lebesgue quasi-norm $\|u\|_{L^{s,\infty}(\mathbb R^N)}$, $s=\frac{N(p-1)}{N-p}$, one obtains the sharp behavior
	\[
	u(x)\asymp |x|^{-\frac{N-p}{p-1}}
	\qquad\text{as }|x|\to\infty .
	\]
	In the nonlocal setting, however, the nonlinearity in \eqref{1.2} has a convolution structure, which differs from the local nonlinearity $|u|^{p^*-2}u$. Therefore, the scaling and doubling arguments of \cite{Vetois} cannot be applied directly to derive preliminary upper bounds, and suitable bounds for the weak Lebesgue quasi-norm of $u$ are not easy to obtain. Moreover, the anisotropic operator is not invariant under rotations, so the comparison functions have to be adapted to the geometry of $H_0$.
	
	To overcome these obstacles, we develop an approach based on an anisotropic De Giorgi-Moser iteration, inspired by the works of Xiang \cite{Xiang} and of Dai, Li and Liu \cite{Dai}. We first prove that nonnegative weak solutions of \eqref{1.5} are locally bounded and satisfy the preliminary decay estimate
	\[
	u(x)\leq \frac{C}{1+H_0(x)^{\frac{N-p}{p}+\sigma}}
	\]
	for some $\sigma>0$. Then, using barriers of the form $H_0^{-\frac{N-p}{p-1}}(1-\delta H_0^{-\varepsilon})$ and the comparison principle in exterior domains established in \cite[Proposition 3.7]{Esposito}, we obtain the sharp upper estimate, while the sharp lower estimate follows by comparing $u$ with the anisotropic $p$-harmonic functions $H_0^{-\frac{N-p}{p-1}}$ in exterior domains, by the same comparison principle. Finally, a scaling argument combined with uniform $C^{1,\alpha}$ estimates yields the upper bound for the gradient, while the lower bound follows from a blow-down argument, in which the rescaled solutions converge to a multiple of $H_0^{-\frac{N-p}{p-1}}$. Our second main result is the following.
	
	\begin{thm}[Sharp asymptotic estimates]\label{thm1.2}
		Let $1<p<N$, $0<\mu<N$ with $\mu\le 2p$, and let $u\in D^{1,p}(\R^N)$ be a positive weak solution of \eqref{1.2}. Then $u\in L^\infty(\R^N)\cap C^{1,\alpha}_{\rm loc}(\R^N)$ for some $\alpha\in(0,1)$, and there exist $R_0>1$ and positive constants $c_1,C_1,c_2,C_2$, depending on $N,p,\mu,H$ and $u$, such that
		\begin{equation}\label{1.decay}
			\frac{c_1}{H_0(x)^{\frac{N-p}{p-1}}}\le u(x)\le \frac{C_1}{H_0(x)^{\frac{N-p}{p-1}}}
			\qquad x\in B_{H_0}^c(0,R_0),
		\end{equation}
		and
		\begin{equation}\label{1.grad}
			\frac{c_2}{H_0(x)^{\frac{N-1}{p-1}}}\le H(\nabla u(x))\le \frac{C_2}{H_0(x)^{\frac{N-1}{p-1}}}
			\qquad x\in B_{H_0}^c(0,R_0).
		\end{equation}
	\end{thm}
	Since $u$ is positive and of class $C^1$, Theorem \ref{thm1.2} also yields the global bounds
	\[
	\frac{c}{1+H_0(x)^{\frac{N-p}{p-1}}}\le u(x)\le\frac{C}{1+H_0(x)^{\frac{N-p}{p-1}}},\qquad
	H(\nabla u(x))\le \frac{C}{1+H_0(x)^{\frac{N-1}{p-1}}}\qquad x\in\R^N,
	\]
	and, in particular, it applies to every positive extremal of \eqref{1.12}, suitably normalized. The decay rate $\frac{N-p}{p-1}$ is that of the fundamental solution $H_0^{-\frac{N-p}{p-1}}$ of $-\Delta_p^H$ and of the extremals $U^H_{\tau,x_0}$ of \eqref{1.3}.
	As in \cite{Esposito}, since the moving plane method is not available, the key ingredient in the proof of the lower bound for the gradient is the following classification result, which is \cite[Theorem 1.3]{Esposito}.
	\begin{thm}[{\cite[Theorem 1.3]{Esposito}}]\label{thm.class}
		Let $v\in C^{1,\alpha}_{\rm loc}(\R^N\setminus\{0\})$ be a positive weak solution of
		$-\Delta_p^Hv=0$ in $\R^N\setminus\{0\}$. Assume that there exist positive constants
		$c,C,\widehat C$ such that
		\[
		\frac{c}{H_0(x)^{\frac{N-p}{p-1}}}\le v(x)\le\frac{C}{H_0(x)^{\frac{N-p}{p-1}}}
		\quad\text{and}\quad
		|\nabla v(x)|\le\frac{\widehat C}{H_0(x)^{\frac{N-1}{p-1}}}
		\qquad\text{for all }x\in\R^N\setminus\{0\}.
		\]
		Then $v=\bar c\,H_0^{-\frac{N-p}{p-1}}$ for some $\bar c>0$.
	\end{thm}
		Having established the regularity and asymptotic properties of solutions in the whole space, we turn to critical nonlocal problems in bounded domains. In this setting, the loss of compactness is due to the critical anisotropic Sobolev embedding $W_0^{1,p}(\Omega)\hookrightarrow L^r(\Omega)$, which is compact for $1\leq r<p^*$ but not for $r=p^*$. In the classical case of the Laplacian, Br\'ezis and Nirenberg \cite{Brezis} showed that, although the critical problem has no positive solutions in star-shaped domains when $\lambda\le0$, adding a linear perturbation $\lambda u$ with $0<\lambda<\lambda_1$ restores existence, the answer depending on the dimension. They obtained solutions for every $\lambda\in(0,\lambda_1)$ when $N\ge4$, and only for $\lambda$ in a subinterval of $(0,\lambda_1)$ when $N=3$. Their key idea was to show that the mountain-pass level lies below the critical level at which compactness fails, by testing the functional with suitably truncated Aubin-Talenti bubbles. For the $p$-Laplacian, the corresponding results were obtained by Garc\'ia Azorero and Peral \cite{Azorero} and by Guedda and V\'eron \cite{Guedda}, where the threshold dimension $N=4$ is replaced by $N=p^2$. In the nonlocal setting, Gao and Yang \cite{Gao} studied the Br\'ezis-Nirenberg problem for the critical Choquard equation involving the Laplacian, where the compactness threshold is determined by the best constant in the Hardy-Littlewood-Sobolev inequality. Finally, for the anisotropic $p$-Laplacian, Biagi, Esposito, Roncoroni and Vecchi \cite{Biagi} established Br\'ezis-Nirenberg type results for the local critical problem, using the explicit extremals $U^H_{\tau,x_0}$ of \eqref{1.3} as test functions. To the best of our knowledge, the nonlocal problem driven by the anisotropic $p$-Laplacian has not been considered so far. Motivated by these works, we investigate the following nonlocal analogue of the Br\'ezis-Nirenberg problem for the anisotropic $p$-Laplacian:
		\begin{equation}\label{1.4}
			\begin{cases}
				-\Delta_p^H u
				=
				\lambda |u|^{p-2}u
				+
				\left(
				\displaystyle\int_{\Omega}
				\frac{|u(y)|^{p_\mu^*}}{H_0(x-y)^\mu}dy
				\right)
				|u|^{p_\mu^*-2}u
				& \text{in }\Omega,\\
				u=0 & \text{on }\partial\Omega,
			\end{cases}
		\end{equation}
		where $\Omega\subset\mathbb R^N$ is a smooth bounded domain, $\lambda>0$ is a parameter,
		$1<p<N$, and $0<\mu<N$ with $\mu\leq 2p$. Let $\lambda_1=\lambda_1(\Omega)$ denote the first eigenvalue of
		$-\Delta_p^H$ in $W_0^{1,p}(\Omega)$, defined by
		\[
		\lambda_1
		:=
		\inf_{u\in W_0^{1,p}(\Omega)\setminus\{0\}}
		\frac{\displaystyle\int_\Omega H^p(\nabla u) dx}
		{\displaystyle\int_\Omega |u|^p dx}.
		\]
		In contrast with the local problem studied in \cite{Biagi}, where the explicit extremals $U^H_{\tau,x_0}$ of \eqref{1.3} can be used as test functions, no explicit extremal of \eqref{1.12} is known. However, Theorem \ref{thm1.2} provides the precise decay of the extremals and of their gradients, and this is all that is needed to carry out the Br\'ezis-Nirenberg expansions with a family of concentrating extremals. Our next result establishes the existence of nontrivial weak solutions of \eqref{1.4}.
	
	\begin{thm}\label{thm1.3}
		Let $\Omega\subset\mathbb R^N$ be a smooth bounded domain, $1<p<N$ and $0<\mu<N$ with $\mu\le 2p$.
		Then the following assertions hold:
		\begin{enumerate}
			\item[(i)] If $N\geq p^2$, then problem \eqref{1.4} admits a nontrivial weak solution
			$u\in W_0^{1,p}(\Omega)$ for every
			$\lambda\in(0,\lambda_1)$.
			
			\item[(ii)] If $N<p^2$, then there exists
			$\lambda^*\in(0,\lambda_1)$ such that problem \eqref{1.4} admits a nontrivial weak solution
			$u\in W_0^{1,p}(\Omega)$ for every
			$\lambda\in(\lambda^*,\lambda_1)$.
		\end{enumerate}
	\end{thm}
	\textbf{Notation and organization.} Throughout the paper, $B_{H_0}(x,r)=\{y\in\R^N:H_0(y-x)<r\}$ denotes the Wulff ball of radius $r$ centered at $x$, and $\Bc{x}{r}=\R^N\setminus \B{x}{r}$. The letter $C$ denotes a positive constant whose value may change from line to line. In Section \ref{sec2} we collect the properties of the anisotropic geometry that are used throughout the paper. In Section \ref{sec3} we prove an anisotropic version of the concentration-compactness principle and Theorem \ref{thm1}. In Section \ref{sec4} we prove Theorem \ref{thm1.2}. Finally, in Section \ref{sec5} we use the asymptotic estimates of the extremals to prove Theorem \ref{thm1.3}.
	
	\section{Preliminaries}
	\label{sec2}
	In this section, we fix the notation and collect the properties of the anisotropic setting that are used throughout the paper. For further details we refer to \cite{Bellettini, Belloni, CianchiSalani, Cozzi, Ferone} and the references therein.
	
	Let $H:\mathbb{R}^N\to[0,\infty)$ be a convex function of class $C^2(\mathbb{R}^N\setminus\{0\})$, satisfying the following assumptions:
	\begin{equation} \label{h1}
		H(t\xi)=|t|H(\xi),
		\forall\,t\in\mathbb{R},\ \xi\in\mathbb{R}^N, \tag{H1}
	\end{equation}
	\begin{equation} \label{h2}
		H(\xi)>0,
		\forall\,\xi\in\mathbb{R}^N\setminus\{0\}. \tag{H2}
	\end{equation}
	\begin{equation} \label{h3}
		\{\xi\in\mathbb{R}^N:H(\xi)<1\}
		\quad\text{is uniformly convex}, \tag{H3}
	\end{equation}
	where uniform convexity means that the principal curvatures of the boundary of the unit ball associated with $H$ are positive and bounded away from zero. By \eqref{h1}-\eqref{h2} and the convexity of $H$, the function $H$ is a norm on $\R^N$, and there exist constants $0<C_1\leq C_2<\infty$ such that
	\begin{equation} \label{equiv}
		C_1|\xi|\leq H(\xi)\leq C_2|\xi|,
		\qquad \forall\,\xi\in\mathbb{R}^N.
	\end{equation} 
	The dual norm $H_0:\mathbb{R}^N\to[0,\infty)$ of $H$ is defined by
	\[
	H_0(x):=
	\sup_{\{\xi\in\mathbb{R}^N:H(\xi)\leq1\}}
	\langle x , \xi \rangle.
	\]
	The function $H_0$ is again a norm, it belongs to $C^2(\mathbb{R}^N\setminus\{0\})$ and its unit ball is uniformly convex. Moreover, 
	\eqref{equiv} yields
	\begin{equation}\label{equiv0}
		\frac{|x|}{C_2}\le H_0(x)\le \frac{|x|}{C_1}\qquad\text{for all } x\in\R^N.
		\end{equation}
		The following identities are standard; see, for instance, \cite{Bellettini, CianchiSalani, Cozzi, Ciraolo, Esposito}.
			For all $\xi\neq0$, $x\neq0$ and $t\neq0$, the following properties hold:
	\begin{enumerate}[label=\textnormal{(P\arabic*)},leftmargin=*]
		\item \label{P1} $\langle \nabla H(\xi),\xi\rangle=H(\xi)$ and $\langle \nabla H_0(x),x\rangle=H_0(x)$;
		\item \label{P2} $\nabla H$ is $0$-homogeneous and odd, that is, $\nabla H(t\xi)=\operatorname{sgn}(t)\nabla H(\xi)$. In particular, $\nabla H(\xi)=\nabla H\big(\xi/|\xi|\big)$ and $\nabla H(-\xi)=-\nabla H(\xi)$. Moreover, $|\nabla H(\xi)|\le C_2$;
		\item \label{P3} $H_0(\nabla H(\xi))=1$ and $H(\nabla H_0(x))=1$;
		\item \label{P4} $H_0(x)\,\nabla H\big(\nabla H_0(x)\big)=x$;
		\item \label{P5} $\langle x,\xi\rangle\le H_0(x)H(\xi)$ for all $x,\xi\in\R^N$. In particular, by \ref{P3}, $|\langle\nabla H(\xi),\eta\rangle|\le H(\eta)$ for all $\eta\in\R^N$.
	\end{enumerate}
	For $x\in\R^N$ and $r>0$ we set $\B{x}{r}:=\{y\in\R^N: H_0(y-x)<r\}$. Since $H_0$ is a norm, the triangle inequality $H_0(x+y)\le H_0(x)+H_0(y)$ holds, and $H_0(x-y)=H_0(y-x)$. Hence $\B{x}{r}=x+r\B{0}{1}$ and $|\B{x}{r}|=\kappa_N r^N,\qquad \kappa_N:=|\B{0}{1}|.$
	By the layer-cake formula, for every measurable $f:[\tau_1,\tau_2]\to[0,\infty]$, $0\le\tau_1<\tau_2\le\infty$,
	\begin{equation}\label{polar}
		\int_{\{\tau_1<H_0(x)<\tau_2\}} f(H_0(x))dx=N\kappa_N\int_{\tau_1}^{\tau_2} f(r)\ r^{N-1}dr .
	\end{equation}
	If $\hat\eta\in C^1([0,\infty))$ is constant near $0$ and $\eta(x):=\hat\eta(H_0(x-x_0))$, then $\eta$ is $C^1$ and, by \eqref{h1} and \ref{P3},
	\begin{equation}\label{cutoff}
		H(\nabla\eta(x))=|\hat\eta'(H_0(x-x_0))|.
	\end{equation}
	All cut-off functions in this paper are of this form. For instance, if $\hat\eta=1$ on $[0,r_1]$, $\hat\eta=0$ on $[r_2,\infty)$ and $|\hat\eta'|\le 2/(r_2-r_1)$, then $H(\nabla \eta)\le 2/(r_2-r_1)$.
	
	For $1<p<N$, the anisotropic $p$-Laplacian is defined by
	\[\Delta_p^H u :=
	\operatorname{div}\big(a(\nabla u)\big),\qquad a(\xi):=
	H^{p-1}(\xi)\nabla H(\xi)\ \ (\xi\neq0),\quad a(0):=0 .
	\]
	For $H(\xi)=|\xi|$ it reduces to the $p$-Laplacian. Note that $a=\nabla_\xi\big(\tfrac1p H^p\big)$ on $\R^N\setminus\{0\}$ and that $a$ is continuous on $\R^N$. By \eqref{equiv}, \ref{P1}, \ref{P2} and \ref{P5},
	\begin{equation}\label{struct}
		\langle a(\xi),\xi\rangle=H^p(\xi)\ge C_1^p|\xi|^p,\qquad |a(\xi)|\le C|\xi|^{p-1},\qquad |\langle a(\xi),\eta\rangle|\le H^{p-1}(\xi)H(\eta),
	\end{equation}
	for all $\xi,\eta\in\R^N$. Since $H$ is a norm with strictly convex unit ball and $p>1$, the function $\xi\mapsto H^p(\xi)$ is strictly convex, and there exist constants $\gamma,\Gamma>0$ such that
	\begin{equation}\label{hessHp}
		\sum_{i,j=1}^N\big(\mathrm{Hess}(H^p)(\xi)\big)_{ij}\zeta_i\zeta_j\ge\gamma|\xi|^{p-2}|\zeta|^2,\qquad \sum_{i,j=1}^N\big|\big(\mathrm{Hess}(H^p)(\xi)\big)_{ij}\big|\le\Gamma|\xi|^{p-2}
	\end{equation}
	for all $\xi\in\R^N\setminus\{0\}$ and $\zeta\in\R^N$, see \cite{Cozzi}. Since $Da=\frac1p\mathrm{Hess}(H^p)$, \eqref{hessHp} gives
	\begin{equation}\label{ellip}
		\lambda_H|\xi|^{p-2}|\eta|^2\le\langle Da(\xi)\eta,\eta\rangle,\qquad |Da(\xi)|\le\Lambda_H|\xi|^{p-2}\qquad\text{for all }\xi\neq0,\ \eta\in\R^N,
	\end{equation}
	with $\lambda_H=\gamma/p$ and $\Lambda_H=\Gamma/p$.
	
	The operator $\Delta_p^H$ is $(p-1)$-homogeneous, and problem \eqref{1.2} is invariant under translations and dilations: if $u$ solves \eqref{1.2}, then so does $u_{\sigma,y_0}(x):=\sigma^{\frac{N-p}{p}}u(\sigma x+y_0)$ for every $\sigma>0$ and $y_0\in\R^N$, and
	\begin{equation}\label{invariance}
		\int_{\R^N}H^p(\nabla u_{\sigma,y_0})\,dx=\int_{\R^N}H^p(\nabla u)\,dx,\quad  \int_{\R^N} \int_{\R^N} \frac{|u_{\sigma,y_0}(x)|^{\p} |u_{\sigma,y_0}(y)|^{\p} }{H_0(x-y)^\mu} dxdy = \int_{\R^N} \int_{\R^N} \frac{|u(x)|^{\p} |u(y)|^{\p} }{H_0(x-y)^\mu}dx dy.
	\end{equation}
	 Throughout, $\D$ is endowed with the norm $\|u\|:=\|H(\nabla u)\|_{L^p(\R^N)}$, which is equivalent to the standard one by \eqref{equiv}.
	
	By \eqref{struct} and \eqref{ellip}, $-\Delta_p^H$ satisfies the structure conditions of the classical regularity theory for quasilinear equations with $p$-growth, which gives the following facts.
	\begin{prop}[\cite{Serrin, Trudinger, Vazquez}]\label{prop2.reg}
		Let $\Omega\subseteq\R^N$ be open, $c\in L^t_{\rm loc}(\Omega)$ with $t>\frac Np$, and $u\in W^{1,p}_{\rm loc}(\Omega)$.
		\begin{enumerate}
			\item[(a)] If $u\ge0$ is a weak subsolution of $-\Delta_p^H u=c(x)u^{p-1}$ in $\Omega$, $\B{x_0}{1}\subset\Omega$ and $s\ge p$, then $\sup_{\B{x_0}{1/2}}u\le C\|u\|_{L^s(\B{x_0}{1})}$, where $C$ depends only on $N,p,s,t,H$ and an upper bound for $\|c\|_{L^t(\B{x_0}{1})}$.
			\item[(b)] If $u$ is a weak solution of $-\Delta_p^H u=c(x)|u|^{p-2}u$ in $\Omega$, then $u\in C^{0,\beta}_{\rm loc}(\Omega)$ for some $\beta\in(0,1)$.
			\item[(c)] If $\Omega$ is connected and $u\ge0$, $u\not\equiv0$, is a weak supersolution of $-\Delta_p^H u=0$ in $\Omega$ (for instance, a weak solution of $-\Delta_p^H u=c(x)u^{p-1}$ with $c\ge0$), then $u>0$ in $\Omega$, by the weak Harnack inequality \cite{Trudinger}, see also \cite{Vazquez} for the strong maximum principle.
			\item[(d)] If $u\in L^\infty_{\rm loc}(\Omega)$ is a weak solution of $-\Delta_p^H u=g$ with $g\in L^\infty_{\rm loc}(\Omega)$, then $u\in C^{1,\alpha}_{\rm loc}(\Omega)$ for some $\alpha\in(0,1)$, and, for $\Omega''\subset\subset\Omega'\subset\subset\Omega$, $\|u\|_{C^{1,\alpha}(\overline{\Omega''})}\le C$, where $\alpha$ and $C$ depend only on $N,p,H,\operatorname{dist}(\Omega'',\partial\Omega')$, $\|u\|_{L^\infty(\Omega')}$ and $\|g\|_{L^\infty(\Omega')}$ \cite{DiBenedetto, Tolksdorf, Lieberman}; see also \cite{AntoniniCiraoloFarina, Castorina}.
		\end{enumerate}
	\end{prop}
	\begin{prop}[{\cite[Proposition 3.7]{Esposito}}]\label{prop2.ecp}
		Let $\Omega$ be an exterior domain with $\R^N\setminus\Omega$ bounded, and let $0\le V\le W$ in $\Omega$ with $W \in L^{\frac{N}{p}} (\Omega)$. Let $u \in D^{1,p}(\Omega)$ be a weak subsolution of $-\Delta_p^H u = V |u|^{p-2}u$ in $\Omega$, and let $v \in W^{1,p}_{\rm loc}(\overline\Omega)\cap C(\overline\Omega)$ be a positive weak supersolution of $-\Delta_p^H v = W v^{p-1}$ in $\Omega$ with $\inf_{\partial \Omega} v >0$ and
		\[
		\limsup_{R \to \infty} \frac{1}{R} \int_{\B{0}{2R} \setminus \B{0}{R}} |u|^p |\nabla \log v|^{p-1}\, dx = 0.
		\]
		If $u \le v$ on $\partial \Omega$, then $u \le v$ in $\Omega$.
	\end{prop}

	By duality, Proposition \ref{Hardy} is equivalent to the boundedness of the Riesz-type potential $\conv{f}(x):=\int_{\R^N}f(y)H_0(x-y)^{-\mu}\,dy$:
	\begin{equation}\label{HLSop}
		\big\|\conv{f}\big\|_{L^{m}(\R^N)}\le C\|f\|_{L^{n}(\R^N)},\qquad \frac1m=\frac1n+\frac{\mu}{N}-1,\quad 1<n<\frac{N}{N-\mu}.
	\end{equation}
	Moreover, if $u$ is a minimizer of \eqref{1.12}, then so is $|u|$, since $H$ is even, and, by the Lagrange multiplier rule, $U:=\Sm^{1/(2\p-p)}u$ is a weak solution of \eqref{1.2} with
	\begin{equation}\label{EL}
		\int_{\R^N}H^p(\nabla U)\,dx= \int_{\R^N} \int_{\R^N} \frac{|U(x)|^{\p} |U(y)|^{\p}}{H_0(x-y)^\mu} dx dy =\Sm^{\frac{2N-\mu}{N+p-\mu}}.
	\end{equation}
	Finally, we need the following decay estimate for the Riesz-type potential; it is used to obtain the decay of the potential $V$ in \eqref{1.5} for the Choquard equation.
	\begin{lem}
		\label{lem2.riesz}
		Let $0<\mu<N$, $q>0$, $\beta>0$ and $R\ge1$. Assume that $u\in L^\infty(\B{0}{R})$ and
		$0\le u(x)\le C_1 H_0(x)^{-\beta}$ in $\Bc{0}{R}$, where $C_1>0$ and $q\beta>N-\mu.$
		Then there exists $C>0$ such that, for all $x\in \Bc{0}{2R}$,
		\[
		\conv{u^q}(x)
		\le
		\left\{
		\begin{aligned}
			& C H_0(x)^{N-\mu-q\beta}, \qquad && \text{if } N-\mu <q\beta<N,\\
			& C H_0(x)^{-\mu}\log H_0(x), \qquad && \text{if } q\beta=N,\\
			& C H_0(x)^{-\mu}, \qquad && \text{if } q\beta>N.
		\end{aligned}
		\right.
		\]
	\end{lem}
	\begin{proof}
		Fix $x$ with $H_0(x)\ge 2R$ and split $\mathbb R^N=A_1\cup A_2\cup A_3$, where $A_1=\{H_0(y)\le H_0(x)/2\}$,
		$A_2=\{H_0(x)/2< H_0(y)< 2H_0(x)\}$
		and $A_3=\{H_0(y)\ge 2H_0(x)\}$; let
		$I_j:=\int_{A_j}u^q(y)H_0(x-y)^{-\mu}\,dy$.
		On $A_1$, $H_0(x-y)\ge \frac12H_0(x)$; hence, since $u\in L^\infty(\B{0}{R})$, \eqref{polar} gives
		\[
		I_1\le C H_0(x)^{-\mu}\Big(1+\int_{R}^{H_0(x)/2}\rho^{N-1-q\beta}\,\mathrm{d}\rho\Big)
		\le
		\begin{cases}
			C H_0(x)^{N-\mu-q\beta},
			& q\beta<N,\\
			C H_0(x)^{-\mu}\log H_0(x),
			& q\beta=N,\\
			C H_0(x)^{-\mu},
			& q\beta>N.
		\end{cases}
		\]
		On $A_2$, $u^q(y)\le CH_0(x)^{-q\beta}$ and $H_0(x-y)\le 3H_0(x)$, so
		$I_2\le C H_0(x)^{-q\beta}\int_0^{3H_0(x)}\rho^{N-1-\mu}\,\mathrm{d}\rho\le CH_0(x)^{N-\mu-q\beta}$.
		On $A_3$, $H_0(x-y)\ge\frac12H_0(y)$, so, since $q\beta+\mu>N$,
		$I_3 \le C\int_{2H_0(x)}^\infty \rho^{N-1-q\beta-\mu}\,\mathrm{d}\rho\le
		C H_0(x)^{N-\mu-q\beta}$.
		Since $N-\mu-q\beta<-\mu$ if $q\beta>N$, and $H_0(x)^{-\mu}\le(\log2)^{-1}H_0(x)^{-\mu}\log H_0(x)$ if $q\beta=N$, the claim follows.
	\end{proof}

	\section{Existence of extremals: proof of Theorem \ref{thm1}}
	\label{sec3}
	In this section, we prove Theorem \ref{thm1} by establishing the attainability of the optimal constant $\Sm$ in \eqref{1.12}. Compared with the Euclidean setting, the kernel $H_0(x-y)^{-\mu}$ and the energy $\int H^p(\nabla u)$ are, in general, not invariant under rotations (they are invariant only under the linear isometries of $H$), so the symmetric decreasing rearrangement argument of Lieb \cite{Lieb1} is not available. Our approach is based on the concentration-compactness principle of Lions \cite{Lions1, Lions2, Lions3, Lions4}. 
	\begin{lem}
		\label{lem2.1} Let $\{\rho_i\}$ be a sequence of nonnegative functions in $L^1(\R^N)$ satisfying $\int_{\R^N} \rho_i\, dx = L$, where $L>0$ is fixed. Then, up to a subsequence, one of the following alternatives holds.\\
		\textbf{(i) Vanishing.} For every $R > 0$,
		\[
		\lim_{i \to \infty} \sup_{w \in \R^N} \int_{\B{w}{R}} \rho_i \,dx = 0.
		\]
		\textbf{(ii) Concentration.} There exists a sequence $\{w_i\}\subset\R^N$ such that for every $\varepsilon > 0$ there exists $R_\varepsilon > 0$ satisfying
		\[
		\int_{\B{w_i}{R_\varepsilon}} \rho_i \,dx \ge L - \varepsilon
		\quad \text{for all } i \in \mathbb{N}.
		\]
		\textbf{(iii) Dichotomy.} There exists $\kappa\in(0,L)$ such that for every $\varepsilon > 0$ there exist $R_\varepsilon > 0$, $i_\varepsilon\in\mathbb N$, a sequence $\{w_i\} \subset \R^N$ and a sequence $R_i\to\infty$ such that, for all $i\ge i_\varepsilon$,
		\[
		\Big| \kappa - \int_{\B{w_i}{R_\varepsilon}} \rho_i\,dx \Big| \le \varepsilon,\qquad
		\Big| (L - \kappa) - \int_{\Bc{w_i}{R_i}} \rho_i\,dx \Big| \le \varepsilon .
		\]
	\end{lem}
	Since $H_0$ is a norm, Wulff balls satisfy the triangle inequality, and Lemma \ref{lem2.1} follows exactly as in the proof of \cite[Lemma I.1]{Lions1}.
	
	Let $\{\tilde{u}_i\}$ be a minimizing sequence for \eqref{1.12}, that is,
	\[
	\int_{\R^N}\int_{\R^N}\frac{|\tilde u_i(x)|^{\p}|\tilde u_i(y)|^{\p}}{H_0(x-y)^{\mu}}dx dy=1\quad\text{for all } i,\qquad \|H(\nabla \tilde u_i)\|^p_{L^p(\R^N)} \to \Sm .
	\]
	 Define the nonnegative functions
	 \begin{equation}\label{rho}
	 	\tilde\rho_i(x) := H^p(\nabla \tilde u_i(x)) + \bigg(\int_{\R^N}\frac{|\tilde u_i(y)|^{\p}}{H_0(x-y)^{\mu}}\,dy\bigg) |\tilde u_i(x)|^{\p},
	 \end{equation}
	 which belong to $L^1(\R^N)$, and let
	 \[
	 L_i:= \int_{\R^N} \tilde\rho_i(x)\, dx=\int_{\R^N}H^p(\nabla\tilde u_i)\,dx+1 .
	 \]
	 Clearly $L_i\to L:=\Sm+1$, and since $\Sm>0$ we have $L>1$.
	For $R\ge0$, define
	\[\tilde Q_i(R):=\sup_{ w \in\R^N}\int_{\B{w}{R}}\tilde\rho_idx.\]
	 The function $\tilde Q_i$ is a nondecreasing continuous function such that $\tilde Q_i(0)=0$ and $\lim_{R\to\infty}\tilde Q_i(R)=L_i$. Since $L_i>1$, we can choose $\sigma_i>0$ such that $\tilde Q_i(\sigma_i)=\frac12$. Define
	 \[
	 u_i(x) :=\sigma_i^{\frac{N- p}{p}}\tilde u_i(\sigma_i x).
	 \]
	 Because $H(\nabla u_i(x))=\sigma_i^{\frac Np}H(\nabla\tilde u_i(\sigma_ix))$, we have
	 \[
	 \int_{\R^N}H^p(\nabla u_i)\,dx=\int_{\R^N}H^p(\nabla \tilde u_i)\,dx\qquad\text{and}\qquad \int_{\R^N} \int_{\R^N} \frac{|u_i(x)|^{\p} |u_i(y)|^{\p} }{H_0(x-y)^\mu}\, dx\,dy = 1,
	 \]
	 so $\{u_i\}$ is still a minimizing sequence. Define
	 \[
	 \rho_i(x) := H^p(\nabla u_i(x)) + \bigg(\int_{\R^N}\frac{|u_i(y)|^{\p}}{H_0(x-y)^{\mu}}\,dy\bigg) |u_i(x)|^{\p}.
	 \]
	 Therefore,
	 \[
	 \sup_{w\in\R^N}\int_{\B{w}{1}}\rho_i(x)\,dx=\sup_{w\in\R^N}\int_{\B{\sigma_iw}{\sigma_i}}\tilde\rho_i(z)\,dz=\tilde Q_i(\sigma_i)=\frac12,
	 \]
	 that is,
	 \begin{equation}\label{2.0}
	 	\sup_{w\in\R^N}\int_{\B{w}{1}}\rho_i(x)\,dx=\frac12\qquad\text{for all } i.
	 \end{equation}
	It rules out the vanishing case (i) in the concentration-compactness principle.
	
	In the following, we will show that the dichotomy case (iii) cannot occur. Consequently, only the concentration case (ii) remains, which will be the focus of our analysis.
	\begin{lem}
		\label{lem2.2}
		Let $\{u_i\} \subset D^{1,p}(\R^N)$ be the minimizing sequence constructed above. Then the dichotomy case \textnormal{(iii)} of Lemma \ref{lem2.1} does not occur.
	\end{lem}
	\begin{proof}
	On the contrary, we assume that dichotomy occurs. Then there exists $\kappa\in(0,L)$ such that for every $\varepsilon>0$ there are sequences $\{w_i\}\subset\R^N$ and $R_i\to\infty$ satisfying
	\begin{equation}\label{2.1}
		\Big|\kappa-\int_{\B{w_i}{R_0}}\rho_i(x)\,dx\Big|<\varepsilon\qquad\text{and}\qquad\int_{\B{w_i}{R_i}\setminus\B{w_i}{R_0}}\rho_i(x)\,dx<\varepsilon
	\end{equation}
	for some $R_0>0$ and all sufficiently large $i$. Choose smooth cut-off functions $\xi,\eta\in C^\infty(\R^N)$ such that $0\le\xi,\eta\le1$,
	\[
	\xi(x)=1 \ \text{ if } H_0(x)\le1,\qquad \xi(x)=0\ \text{ if } H_0(x)\ge2,\qquad \eta(x)=0\ \text{ if } H_0(x)\le\tfrac12,\qquad \eta(x)=1\ \text{ if } H_0(x)\ge1 .
	\]
	Define
	\[
	\xi_i(x):=\xi\Big(\frac{x-w_i}{R_0}\Big),\qquad \eta_i(x):=\eta\Big(\frac{x-w_i}{R_i}\Big),
	\]
	and set $u_i^{(1)}:=\xi_iu_i$ and $u_i^{(2)}:=\eta_iu_i. $
	Then $u_i^{(1)}=u_i$ in $\B{w_i}{R_0}$, $u_i^{(2)}=u_i$ in $\Bc{w_i}{R_i}$, and
	\[
	\operatorname{supp}(\nabla\xi_i)\subset\B{w_i}{2R_0}\setminus\B{w_i}{R_0},\qquad \operatorname{supp}(\nabla\eta_i)\subset\B{w_i}{R_i}\setminus\B{w_i}{R_i/2}.
	\]
	Since $H$ is a norm, it is convex and positively homogeneous, so that
	\[
	H(\nabla(\xi_iu_i))\le H(\xi_i\nabla u_i)+H(u_i\nabla\xi_i)\le\xi_iH(\nabla u_i)+|u_i|H(\nabla\xi_i),
	\]
	and similarly for $\eta_iu_i$. Using the inequality
	\[
	(s+t)^p\le s^p+C_ps^{p-1}t+C_pt^p,\qquad s,t\ge0,\ p>1,
	\]
	we obtain
	\begin{align*}
		&\int_{\R^N}H^p(\nabla u_i)\,dx-\int_{\R^N}H^p(\nabla u_i^{(1)})\,dx-\int_{\R^N}H^p(\nabla u_i^{(2)})\,dx\\
		&\quad\ge\int_{\R^N}\big(1-\xi_i^p-\eta_i^p\big)H^p(\nabla u_i)\,dx\\
		&\qquad-C\int_{\R^N}\Big(|u_i|^pH^p(\nabla\xi_i)+|u_i|^pH^p(\nabla\eta_i)\Big)\,dx\\
		&\qquad-C\int_{\R^N}\Big(\xi_i^{p-1}|u_i|H(\nabla\xi_i)+\eta_i^{p-1}|u_i|H(\nabla\eta_i)\Big)H^{p-1}(\nabla u_i)\,dx .
	\end{align*}
	Assume $4R_0\le R_i$. Then $\xi_i\eta_i\equiv0$, so that $1-\xi_i^p-\eta_i^p\ge0$, and we have
	\begin{align*}
		&\int_{\R^N}H^p(\nabla u_i)\,dx-\int_{\R^N}H^p(\nabla u_i^{(1)})\,dx-\int_{\R^N}H^p(\nabla u_i^{(2)})\,dx\\
		&\quad\ge-C\int_{\R^N}H^p(\nabla\xi_i)|u_i|^p\,dx-C\int_{\R^N}H^p(\nabla\eta_i)|u_i|^p\,dx\\
		&\qquad-C\int_{\R^N}\Big(\xi_i^{p-1}H(\nabla\xi_i)+\eta_i^{p-1}H(\nabla\eta_i)\Big)H^{p-1}(\nabla u_i)|u_i|\,dx\\
		&\quad\ge-C\big(I_{1i}+I_{2i}+J_{1i}+J_{2i}\big),
	\end{align*}
	where
	\[
	I_{1i}:=\int_{A_{1i}}H^p(\nabla\xi_i)|u_i|^p\,dx,\qquad I_{2i}:=\int_{A_{2i}}H^p(\nabla\eta_i)|u_i|^p\,dx,
	\]
	\[
	J_{1i}:=\int_{A_{1i}}\xi_i^{p-1}H(\nabla\xi_i)H^{p-1}(\nabla u_i)|u_i|\,dx,\qquad J_{2i}:=\int_{A_{2i}}\eta_i^{p-1}H(\nabla\eta_i)H^{p-1}(\nabla u_i)|u_i|\,dx,
	\]
	and
	\[
	A_{1i}:=\{x\in\R^N:\ R_0<H_0(x-w_i)<2R_0\},\qquad A_{2i}:=\Big\{x\in\R^N:\ \frac{R_i}{2}<H_0(x-w_i)<R_i\Big\}.
	\]
	We also write $A_i:=\B{w_i}{R_i}\setminus\B{w_i}{R_0}$. Set $x=w_i+R_0z$ and $v_i(z):=u_i(w_i+R_0z)$. Then $dx=R_0^N\,dz$, the set $A_{1i}$ corresponds to
	$A_1:=\{z\in\R^N:\ 1<H_0(z)<2\}$,
	and
	\[
	H\big(\nabla\xi_i(w_i+R_0z)\big)=\frac1{R_0}H\Big(\nabla_z\big(\xi_i(w_i+R_0z)\big)\Big)=\frac1{R_0}H\big(\nabla\xi(z)\big).
	\]
	Then
	\begin{equation}\label{2.16}
		I_{1i}=R_0^{N-p}\int_{A_1}H^p(\nabla\xi)|v_i|^p\,dz .
	\end{equation}
	Now
	\begin{align*}
		\int_{A_i}\int_{\R^N}\frac{|u_i(x)|^{\p}|u_i(y)|^{\p}}{H_0(x-y)^{\mu}}\,dy\,dx&\ge\int_{A_{1i}}\int_{A_{1i}}\frac{|u_i(x)|^{\p}|u_i(y)|^{\p}}{H_0(x-y)^{\mu}}\,dy\,dx\\
		&=R_0^{2N-\mu}\int_{A_1}\int_{A_1}\frac{|v_i(z)|^{\p}|v_i(z_1)|^{\p}}{H_0(z-z_1)^{\mu}}\,dz\,dz_1 .
	\end{align*}
	Since $H_0(z-z_1)\le4$ on $A_1\times A_1$,
	\[
	\int_{A_i}\int_{\R^N}\frac{|u_i(x)|^{\p}|u_i(y)|^{\p}}{H_0(x-y)^{\mu}}\,dy\,dx\ge4^{-\mu}R_0^{2N-\mu}\Big(\int_{A_1}|v_i|^{\p}\,dz\Big)^2 .
	\]
	Thus, from \eqref{2.1}, we have
	\begin{equation}\label{2.17}
		\int_{A_1}|v_i|^{\p}\,dz\le C\varepsilon^{\frac12}R_0^{-\frac{2N-\mu}{2}} .
	\end{equation}
	The cut-off $\xi$ is fixed, so $H(\nabla\xi)\le C$ a.e. on $A_1$, and \eqref{2.16} gives
	\[
	I_{1i}=R_0^{N-p}\int_{A_1}H^p(\nabla\xi)|v_i|^p\,dz\le CR_0^{N-p}\int_{A_1}|v_i|^p\,dz .
	\]
	Since $\p\ge p$ and $A_1$ is a fixed bounded set, H\"older's inequality yields
	\[
	I_{1i}\le CR_0^{N-p}\int_{A_1}|v_i|^p\,dz\le CR_0^{N-p}\Big(\int_{A_1}|v_i|^{\p}\,dz\Big)^{\frac{p}{\p}}|A_1|^{1-\frac{p}{\p}}\le CR_0^{N-p}\Big(\int_{A_1}|v_i|^{\p}\,dz\Big)^{\frac{p}{\p}} .
	\]
	Using \eqref{2.17},
	\[
	I_{1i}\le CR_0^{N-p}\,\varepsilon^{\frac{p}{2\p}}R_0^{-\frac{p(2N-\mu)}{2\p}}=C\varepsilon^{\frac{p}{2\p}}R_0^{\,N-p-\frac{p(2N-\mu)}{2\p}} .
	\]
	Now, $N-p-\frac{p(2N-\mu)}{2\p}=0 .$
	Thus,
	\begin{equation}\label{2.18}
		I_{1i}\le C\varepsilon^{\frac{p}{2\p}} .
	\end{equation}
	 The dichotomy estimate \eqref{2.1} gives
	\[
	\varepsilon\ge\int_{A_i}\int_{\R^N}\frac{|u_i(x)|^{\p}|u_i(y)|^{\p}}{H_0(x-y)^{\mu}}\,dy\,dx\ge\int_{A_{2i}}\int_{A_{2i}}\frac{|u_i(x)|^{\p}|u_i(y)|^{\p}}{H_0(x-y)^{\mu}}\,dy\,dx \ge (2R_i)^{-\mu}\Big(\int_{A_{2i}}|u_i(x)|^{\p}\,dx\Big)^2,
	\]
	where we have used the triangle inequality, $H_0(x-y)\le H_0(x-w_i)+H_0(y-w_i)\le2R_i$ for $x,y\in A_{2i}$. Hence,
	\begin{equation}\label{2.19}
		\int_{A_{2i}}|u_i(x)|^{\p}\,dx\le C\varepsilon^{\frac12}R_i^{\frac\mu2} .
	\end{equation}
	By the homogeneity of $H_0$ and the boundedness of the derivative of the fixed cut-off, $H(\nabla\eta_i)\le\frac{C}{R_i}$, we have
	\[
	I_{2i}\le CR_i^{-p}\int_{A_{2i}}|u_i|^p\,dx .
	\]
	Using H\"older's inequality and \eqref{2.19},
	\[
	\begin{aligned}
		I_{2i}&\le CR_i^{-p}|A_{2i}|^{1-\frac{p}{\p}}\Big(\int_{A_{2i}}|u_i|^{\p}\,dx\Big)^{\frac{p}{\p}}\le CR_i^{-p}R_i^{N\left(1-\frac{p}{\p}\right)}\Big(\varepsilon^{\frac12}R_i^{\frac\mu2}\Big)^{\frac{p}{\p}}\\
		&=C\varepsilon^{\frac{p}{2\p}}R_i^{-p+N\left(1-\frac{p}{\p}\right)+\frac{\mu p}{2\p}}=C\varepsilon^{\frac{p}{2\p}},
	\end{aligned}
	\]
	since $-p+N-\frac{p(2N-\mu)}{2\p}=0$. Thus,
	\begin{equation}\label{2.20}
		I_{2i}\le C\varepsilon^{\frac{p}{2\p}} .
	\end{equation}
	By H\"older's inequality, $0\le\xi_i,\eta_i\le1$, \eqref{2.1} and \eqref{2.18},
	\[
	\begin{aligned}
		J_{1i}&=\int_{A_{1i}}\xi_i^{p-1}H(\nabla\xi_i)H^{p-1}(\nabla u_i)|u_i|\,dx\le\Big(\int_{A_{1i}}H^p(\nabla u_i)\,dx\Big)^{\frac{p-1}{p}}\Big(\int_{A_{1i}}H^p(\nabla\xi_i)|u_i|^p\,dx\Big)^{\frac1p}\\
		&\le\varepsilon^{\frac{p-1}{p}}I_{1i}^{\frac1p}\le C\varepsilon^{\frac{p-1}{p}+\frac{1}{2\p}},
	\end{aligned}
	\]
	that is,
	\begin{equation}\label{2.21}
		J_{1i}\le C\varepsilon^{\frac{p-1}{p}+\frac{1}{2\p}},\qquad\text{and similarly}\qquad J_{2i}\le C\varepsilon^{\frac{p-1}{p}+\frac{1}{2\p}} .
	\end{equation}
	Therefore, combining \eqref{2.18}, \eqref{2.20} and \eqref{2.21}, we obtain
	\[
	\int_{\R^N}H^p(\nabla u_i)\,dx\ge\int_{\R^N}H^p(\nabla u_i^{(1)})\,dx+\int_{\R^N}H^p(\nabla u_i^{(2)})\,dx-C\Big(\varepsilon^{\frac{p}{2\p}}+\varepsilon^{\frac{p-1}{p}+\frac{1}{2\p}}\Big).
	\]
	Hence
	\begin{equation}\label{2.23}
		\Sm\ge\limsup_{i\to\infty}\bigg(\int_{\R^N}H^p(\nabla u_i^{(1)})\,dx+\int_{\R^N}H^p(\nabla u_i^{(2)})\,dx\bigg)-C\Big(\varepsilon^{\frac{p}{2\p}}+\varepsilon^{\frac{p-1}{p}+\frac{1}{2\p}}\Big).
	\end{equation}
	Next, we claim that
	\begin{equation}\label{2.24}
		K_i:=\int_{\{H_0(x-w_i)<R_0\}}\bigg(\int_{\{H_0(y-w_i)>R_i\}}\frac{|u_i(y)|^{\p}}{H_0(x-y)^{\mu}}\,dy\bigg)|u_i(x)|^{\p}\,dx\longrightarrow0 .
	\end{equation}
	Since $\{u_i\}$ is bounded in $\D$ and $\D\hookrightarrow L^{p^*}(\R^N)$, $\{u_i\}$ is bounded in $L^{p^*}(\R^N)$. Applying H\"older's inequality,
	\[
	\begin{aligned}
		\int_{\{H_0(y-w_i)>R_i\}}\frac{|u_i(y)|^{\p}}{H_0(x-y)^{\mu}}\,dy&\le\Big(\int_{\{H_0(y-w_i)>R_i\}}|u_i(y)|^{p^*}\,dy\Big)^{\frac{2N-\mu}{2N}}\Big(\int_{\{H_0(y-w_i)>R_i\}}\frac{dy}{H_0(x-y)^{2N}}\Big)^{\frac{\mu}{2N}}\\
		&\le C\Big(\int_{\{H_0(y-w_i)>R_i\}}\frac{dy}{H_0(x-y)^{2N}}\Big)^{\frac{\mu}{2N}} .
	\end{aligned}
	\]
	Applying H\"older's inequality again,
	\begin{align*}
		K_i&\le C\Big(\int_{\{H_0(x-w_i)<R_0\}}|u_i(x)|^{p^*}\,dx\Big)^{\frac{2N-\mu}{2N}}\bigg[\int_{\{H_0(x-w_i)<R_0\}}\Big(\int_{\{H_0(y-w_i)>R_i\}}\frac{dy}{H_0(x-y)^{2N}}\Big)dx\bigg]^{\frac{\mu}{2N}}\\
		&\le C\bigg[\int_{\{H_0(x-w_i)<R_0\}}\Big(\int_{\{H_0(y-w_i)>R_i\}}\frac{dy}{H_0(x-y)^{2N}}\Big)dx\bigg]^{\frac{\mu}{2N}} .
	\end{align*}
	Since $H_0(x-w_i)<R_0$ and $H_0(y-w_i)>R_i$, we have $H_0(x-y)\ge H_0(y-w_i)-H_0(x-w_i)\ge H_0(y-w_i)-R_0$. Hence, by \eqref{polar} and since $R_i\ge 4R_0$,
	\[
	\begin{aligned}
		\int_{\{H_0(x-w_i)<R_0\}}\Big(\int_{\{H_0(y-w_i)>R_i\}}\frac{dy}{H_0(x-y)^{2N}}\Big)dx&\le\int_{\{H_0(x-w_i)<R_0\}}dx\int_{\{H_0(y-w_i)>R_i\}}\frac{dy}{\big(H_0(y-w_i)-R_0\big)^{2N}}\\
		&\le CR_0^{N}R_i^{-N}\longrightarrow0
	\end{aligned}
	\]
	as $R_i\to\infty$, for fixed $R_0$. This proves \eqref{2.24}. Set
	\[
	\alpha_i:=\int_{\R^N}\int_{\R^N}\frac{|u_i^{(1)}(x)|^{\p}|u_i^{(1)}(y)|^{\p}}{H_0(x-y)^{\mu}}\,dx\,dy,\qquad \beta_i:=\int_{\R^N}\int_{\R^N}\frac{|u_i^{(2)}(x)|^{\p}|u_i^{(2)}(y)|^{\p}}{H_0(x-y)^{\mu}}\,dx\,dy .
	\]
	Now, by \eqref{2.1} and \eqref{2.18},
	\[
	\bigg|\int_{\R^N}H^p(\nabla u_i^{(1)})\,dx-\int_{\B{w_i}{R_0}}H^p(\nabla u_i)\,dx\bigg|\le\int_{\B{w_i}{2R_0}\setminus\B{w_i}{R_0}}\Big(H^p(\nabla u_i^{(1)})+H^p(\nabla u_i)\Big)\,dx\le C\varepsilon^{\frac{p}{2\p}},
	\]
	where we used $H^p(\nabla u_i^{(1)})\le C\big(H^p(\nabla u_i)+|u_i|^pH^p(\nabla\xi_i)\big)$. Similarly,
	\[
	\bigg|\int_{\R^N}H^p(\nabla u_i^{(2)})\,dx-\int_{\Bc{w_i}{R_i}}H^p(\nabla u_i)\,dx\bigg|\le C\varepsilon^{\frac{p}{2\p}} .
	\]
	Moreover, by \eqref{2.24}, we have
	\[
	\bigg|\alpha_i-\int_{\B{w_i}{R_0}}\bigg(\int_{\R^N}\frac{|u_i(y)|^{\p}}{H_0(x-y)^{\mu}}\,dy\bigg)|u_i(x)|^{\p}\,dx\bigg|\le C\varepsilon+o_i(1),
	\]
	and
	\[
	\bigg|\beta_i-\int_{\Bc{w_i}{R_i}}\bigg(\int_{\R^N}\frac{|u_i(y)|^{\p}}{H_0(x-y)^{\mu}}\,dy\bigg)|u_i(x)|^{\p}\,dx\bigg|\le C\varepsilon+o_i(1).
	\]
	 Combining the gradient and nonlocal estimates with dichotomy gives
	\begin{equation}\label{2.25}
		\bigg|\int_{\R^N}H^p(\nabla u_i^{(1)})\,dx+\alpha_i-\kappa\bigg|\le C\varepsilon^{\frac{p}{2\p}}+o_i(1)
	\end{equation}
	and
	\begin{equation}\label{3.10}
		\bigg|\int_{\R^N}H^p(\nabla u_i^{(2)})\,dx+\beta_i-(L-\kappa)\bigg|\le C\varepsilon^{\frac{p}{2\p}}+o_i(1).
	\end{equation}
	All constants $C$ in \eqref{2.23}, \eqref{2.25} and \eqref{3.10} are independent of $\varepsilon$ and $i$, and $\kappa$ does not depend on $\varepsilon$. We take $\varepsilon=\varepsilon_i:=\frac1i$ in the construction above. For each $i$ we choose an element of the minimizing sequence with sufficiently large index, still denoted by $u_i$, so that every $o_i(1)$ term in \eqref{2.23}, \eqref{2.25} and \eqref{3.10} is at most $\varepsilon_i$. Then \eqref{2.23}, \eqref{2.25} and \eqref{3.10} hold with $\varepsilon$ replaced by $\varepsilon_i\to0$. Moreover, since $\xi_i\eta_i\equiv0$, \eqref{2.1} and \eqref{2.24} give $1-3\varepsilon_i-o_i(1)\le\alpha_i+\beta_i\le1$.
	Since $0\le\alpha_i,\beta_i\le1$, passing to a subsequence we may define
	\[
	\alpha:=\lim_{i\to\infty}\alpha_i,\qquad \beta:=\lim_{i\to\infty}\beta_i .
	\]
	Then $0\le\alpha,\beta\le1$, and by the two bounds above, $\alpha+\beta=1$.
	If possible, assume $\alpha=0$. Then $\beta=1$, that is, $\alpha_{i}\to0$ and $\beta_{i}\to1$. From \eqref{2.25},
	\[
	\int_{\R^N}H^p(\nabla u_{i}^{(1)})\,dx\ge\kappa-C\varepsilon_i^{\frac{p}{2\p}}-\varepsilon_i-\alpha_{i}.
	\]
	Since $\varepsilon_i\to0$ and $\alpha_{i}\to0$, for large $i$ we have $C\varepsilon_i^{\frac{p}{2\p}}+\varepsilon_i\le\frac\kappa4$ and $\alpha_i\le\frac\kappa4$, and hence
	\[
	\int_{\R^N}H^p(\nabla u_{i}^{(1)})\,dx\ge\kappa-\frac\kappa4-\frac\kappa4=\frac\kappa2>0 .
	\]
    By \eqref{hls},
	\[
	\int_{\R^N}H^p(\nabla u_{i}^{(1)})\,dx\ge\Sm\,\alpha_{i}^{\frac{p}{2\p}},\qquad \int_{\R^N}H^p(\nabla u_{i}^{(2)})\,dx\ge\Sm\,\beta_{i}^{\frac{p}{2\p}},
	\]
	and $\beta_{i}\to1$, we have $\int_{\R^N}H^p(\nabla u_{i}^{(2)})\,dx\ge\Sm-o_i(1).$ On the other hand, by \eqref{2.23},
	\[
	\Sm+o_i(1)\ge\int_{\R^N}H^p(\nabla u_{i}^{(1)})\,dx+\int_{\R^N}H^p(\nabla u_{i}^{(2)})\,dx\ge\frac\kappa2+\Sm-o_i(1).
	\]
	Taking $i\to\infty$ yields $\Sm\ge\Sm+\frac\kappa2$, which is not possible. Therefore, $\alpha\neq0$. The case $\beta=0$ is analogous, using the dichotomy estimate and $L-\kappa>0$. Thus
	$0<\alpha,\beta<1$.
	Now
	\[
	\Sm\ge\Sm\Big(\alpha^{\frac{p}{2\p}}+\beta^{\frac{p}{2\p}}\Big).
	\]
	But $0<\frac{p}{2\p}<1$, $\alpha+\beta=1$ and $0<\alpha,\beta<1$. Hence $\alpha^{\frac{p}{2\p}}+\beta^{\frac{p}{2\p}}>1$, which gives a contradiction. Therefore, dichotomy cannot occur.
	\end{proof}
	Since the vanishing and dichotomy alternatives have been excluded, only the concentration alternative remains. Hence, there exists a sequence $\{w_i\}\subset\R^N$ such that for every $\varepsilon>0$ there exists $R_\varepsilon>0$ with
	\[
	\int_{\B{w_i}{R_\varepsilon}^c}\rho_i(x)\,dx<\varepsilon\qquad\text{for all sufficiently large } i .
	\]
	Since the minimizing problem \eqref{1.12} is invariant under translations, we may define
	$v_i(x):=u_i(x+w_i)$.
	Then
	\[
	\int_{\R^N}H^p(\nabla v_i)\,dx=\int_{\R^N}H^p(\nabla u_i)\,dx\qquad\text{and}\]
	\[\int_{\R^N}\int_{\R^N}\frac{|v_i(x)|^{\p}|v_i(y)|^{\p}}{H_0(x-y)^{\mu}}\,dx\,dy=\int_{\R^N}\int_{\R^N}\frac{|u_i(x)|^{\p}|u_i(y)|^{\p}}{H_0(x-y)^{\mu}}\,dx\,dy .
	\]
	Hence $\{v_i\}$ is also a minimizing sequence for the problem under consideration. Moreover, setting $\bar \rho_i(x):=\rho_i(x+w_i)$, we obtain
	\begin{equation}\label{2.5}
		\int_{\Bc{0}{R_\varepsilon}}\bar\rho_i(x)\,dx=\int_{\Bc{w_i}{R_\varepsilon}}\rho_i(x)\,dx<\varepsilon\qquad\text{for all sufficiently large } i .
	\end{equation}
	Thus the translated sequence has a tight density sequence. Since $\{v_i\}$ is bounded in $\D$, there exist $v\in\D$ and a subsequence, still denoted by $\{v_i\}$, such that
	\[
	v_i\rightharpoonup v\quad\text{weakly in }\D,\qquad v_i(x)\to v(x)\quad\text{a.e. in }\R^N .
	\]
	In what follows, we still denote the translated sequence by $\{u_i\}$, its density by $\rho_i$, and its weak limit by $u$. Note that \eqref{2.0} still holds for it.
	
	\begin{lem}\label{lem3.ae}
		Let $\{u_i\}$ be a bounded sequence in $\D$ satisfying
		\begin{equation}\label{A}
			\int_{\Bc{0}{R}}\bigg(\int_{\R^N}\frac{|u_i(y)|^{\p}}{H_0(x-y)^{\mu}}\,dy\bigg)|u_i(x)|^{\p}\,dx\le\varepsilon(R),
		\end{equation}
		where $\varepsilon(R)\to0$ as $R\to\infty$, uniformly for sufficiently large $i$. Suppose, up to a subsequence, $u_i\rightharpoonup u$ weakly in $\D$ and $u_i(x)\to u(x)$ a.e. in $\R^N$. Then, up to a further subsequence,
		\[
		\bigg(\int_{\R^N}\frac{|u_i(y)|^{\p}}{H_0(x-y)^{\mu}}\,dy\bigg)|u_i(x)|^{\p}\longrightarrow\bigg(\int_{\R^N}\frac{|u(y)|^{\p}}{H_0(x-y)^{\mu}}\,dy\bigg)|u(x)|^{\p}\qquad\text{a.e. } x\in\R^N .
		\]
	\end{lem}
	\begin{proof}
		Define
		\[
		I_\mu(f)(x):=\int_{\R^N}\frac{f(y)}{H_0(x-y)^{\mu}}\,dy .
		\]
		We want to prove that $I_\mu(|u_i|^{\p})|u_i|^{\p}\to I_\mu(|u|^{\p})|u|^{\p}$ in measure on $\R^N$. Then a subsequence converges a.e. and by Fatou's lemma,
		\begin{equation}\label{B}
			\int_{\{H_0(x)>R\}}I_\mu(|u|^{\p})(x)|u(x)|^{\p}\,dx\le\varepsilon(R).
		\end{equation}
		Observe that, for $\lambda>0$,
		\begin{align*}
			&\Big|\Big\{\big|I_\mu(|u_i|^{\p})|u_i|^{\p}-I_\mu(|u|^{\p})|u|^{\p}\big|\ge10\lambda\Big\}\Big|\\
			&\le\Big|\Big\{\big|I_\mu(|u_i|^{\p})|u_i|^{\p}-I_\mu(|u_i|^{\p})|u_i|^{\p}\chi_{\B{0}{R}}\big|\ge2\lambda\Big\}\Big|\\
			&\quad+\Big|\Big\{\big|I_\mu(|u_i|^{\p})|u_i|^{\p}\chi_{\B{0}{R}}-I_\mu(|u_i|^{\p}\chi_{\B{0}{R}})|u_i|^{\p}\chi_{\B{0}{R}}\big|\ge2\lambda\Big\}\Big|\\
			&\quad+\Big|\Big\{\big|I_\mu(|u_i|^{\p}\chi_{\B{0}{R}})|u_i|^{\p}\chi_{\B{0}{R}}-I_\mu(|u|^{\p}\chi_{\B{0}{R}})|u|^{\p}\chi_{\B{0}{R}}\big|\ge2\lambda\Big\}\Big|\\
			&\quad+\Big|\Big\{\big|I_\mu(|u|^{\p}\chi_{\B{0}{R}})|u|^{\p}\chi_{\B{0}{R}}-I_\mu(|u|^{\p})|u|^{\p}\chi_{\B{0}{R}}\big|\ge2\lambda\Big\}\Big|\\
			&\quad+\Big|\Big\{\big|I_\mu(|u|^{\p})|u|^{\p}\chi_{\B{0}{R}}-I_\mu(|u|^{\p})|u|^{\p}\big|\ge2\lambda\Big\}\Big|\\
			&\le\frac{1}{2\lambda}\int_{\Bc{0}{R}}\bigg(\int_{\R^N}\frac{|u_i(y)|^{\p}}{H_0(x-y)^{\mu}}\,dy\bigg)|u_i(x)|^{\p}\,dx\\
			&\quad+\frac{1}{2\lambda}\int_{\B{0}{R}}\bigg(\int_{\R^N}\frac{|u_i(y)|^{\p}-|u_i(y)|^{\p}\chi_{\B{0}{R}}(y)}{H_0(x-y)^{\mu}}\,dy\bigg)|u_i(x)|^{\p}\,dx\\
			&\quad+\Big|\Big\{\big|I_\mu(|u_i|^{\p}\chi_{\B{0}{R}})|u_i|^{\p}-I_\mu(|u|^{\p}\chi_{\B{0}{R}})|u|^{\p}\big|\ge2\lambda\Big\}\cap\B{0}{R}\Big|\\
			&\quad+\frac{1}{2\lambda}\int_{\B{0}{R}}\bigg(\int_{\R^N}\frac{|u(y)|^{\p}-|u(y)|^{\p}\chi_{\B{0}{R}}(y)}{H_0(x-y)^{\mu}}\,dy\bigg)|u(x)|^{\p}\,dx\\
			&\quad+\frac{1}{2\lambda}\int_{\Bc{0}{R}}\bigg(\int_{\R^N}\frac{|u(y)|^{\p}}{H_0(x-y)^{\mu}}\,dy\bigg)|u(x)|^{\p}\,dx .
		\end{align*}
		By using Tonelli's theorem (the second and fourth integrals are bounded by the integrals over $y\in\Bc{0}{R}$, which by symmetry are at most the first and the last ones, respectively), \eqref{A} and \eqref{B},
		\begin{equation}\label{C}
			\begin{aligned}
				&\Big|\Big\{\big|I_\mu(|u_i|^{\p})|u_i|^{\p}-I_\mu(|u|^{\p})|u|^{\p}\big|\ge10\lambda\Big\}\Big|\\
				&\le\frac{2\varepsilon(R)}{\lambda}+\Big|\Big\{\big|I_\mu(|u_i|^{\p}\chi_{\B{0}{R}})|u_i|^{\p}-I_\mu(|u|^{\p}\chi_{\B{0}{R}})|u|^{\p}\big|\ge2\lambda\Big\}\cap\B{0}{R}\Big| .
			\end{aligned}
		\end{equation}
		We first show that
		\begin{equation}\label{D}
			I_\mu(|u_i|^{\p}\chi_{\B{0}{R}})\longrightarrow I_\mu(|u|^{\p}\chi_{\B{0}{R}})\qquad\text{in measure on }\B{0}{R}.
		\end{equation}
		Denote
		\[
		I_\mu^K(u)(x):=\int_{\Bc{x}{K}}\frac{u(y)}{H_0(x-y)^{\mu}}\,dy .
		\]
		Since $\{u_i\}$ is bounded in $L^{p^*}(\R^N)$ and $u_i(x)\to u(x)$ a.e. in $\R^N$, we have $|u_i|^{\p}\rightharpoonup|u|^{\p}$ in $L^{\frac{2N}{2N-\mu}}(\R^N)$. For every fixed $x\in\R^N$, $K>0$ and $R>0$,
		\[
		I_\mu^K(|u_i|^{\p}\chi_{\B{0}{R}})(x)\longrightarrow I_\mu^K(|u|^{\p}\chi_{\B{0}{R}})(x)\qquad\text{as } i\to\infty,
		\]
		because
		$H_0(x-\cdot)^{-\mu}\chi_{\Bc{x}{K}}\chi_{\B{0}{R}}\in L^{\frac{2N}{\mu}}(\R^N).$
		Therefore, by pointwise convergence and the finite measure of $\B{0}{R}$, we obtain convergence in measure on this ball. In particular, for every $t>0$,
		\begin{equation}\label{E}
			\Big|\Big\{\big|I_\mu^K(|u_i|^{\p}\chi_{\B{0}{R}})-I_\mu^K(|u|^{\p}\chi_{\B{0}{R}})\big|\ge t\Big\}\cap\B{0}{R}\Big|=o_i(1),
		\end{equation}
		where $o_i(1)\to0$ as $i\to\infty$. On the other hand,
		\begin{align}
			&\Big\|I_\mu(|u_i|^{\p}\chi_{\B{0}{R}})-I_\mu^K(|u_i|^{\p}\chi_{\B{0}{R}})\Big\|_{L^1(\R^N)}\nonumber\\
			&\le\int_{\R^N}\bigg|\int_{\B{x}{K}}\frac{|u_i(y)|^{\p}\chi_{\B{0}{R}}(y)}{H_0(x-y)^{\mu}}\,dy\bigg|\,dx\nonumber\\
			&\le\bigg\|\int_{\B{y}{K}}\frac{dx}{H_0(x-y)^{\mu}}\bigg\|_{L^\infty(\R^N)}\int_{\R^N}|u_i(x)|^{\p}\chi_{\B{0}{R}}(x)\,dx\nonumber\\
			&\le C\|u_i\|^{\p}_{L^{\p}(\B{0}{R})}K^{N-\mu}\nonumber\\
			&\le CK^{N-\mu}|\B{0}{R}|^{1-\frac{\p}{p^*}}\Big(\int_{\R^N}|u_i|^{p^*}\,dx\Big)^{\frac{\p}{p^*}}\le C_RK^{N-\mu}.\label{F}
		\end{align}
		Similarly,
		\begin{equation}\label{G}
			\Big\|I_\mu(|u|^{\p}\chi_{\B{0}{R}})-I_\mu^K(|u|^{\p}\chi_{\B{0}{R}})\Big\|_{L^1(\R^N)}\le C_RK^{N-\mu}.
		\end{equation}
		From \eqref{E}, \eqref{F} and \eqref{G}, for any $t>0$, we have
		\begin{align*}
			&\Big|\Big\{\big|I_\mu(|u_i|^{\p}\chi_{\B{0}{R}})-I_\mu(|u|^{\p}\chi_{\B{0}{R}})\big|\ge3t\Big\}\cap\B{0}{R}\Big|\\
			&\le\Big|\Big\{\big|I_\mu(|u_i|^{\p}\chi_{\B{0}{R}})-I_\mu^K(|u_i|^{\p}\chi_{\B{0}{R}})\big|\ge t\Big\}\cap\B{0}{R}\Big|\\
			&\quad+\Big|\Big\{\big|I_\mu^K(|u_i|^{\p}\chi_{\B{0}{R}})-I_\mu^K(|u|^{\p}\chi_{\B{0}{R}})\big|\ge t\Big\}\cap\B{0}{R}\Big|\\
			&\quad+\Big|\Big\{\big|I_\mu^K(|u|^{\p}\chi_{\B{0}{R}})-I_\mu(|u|^{\p}\chi_{\B{0}{R}})\big|\ge t\Big\}\cap\B{0}{R}\Big|\\
			&\le\frac{2O(K)}{t}+o_i(1).
		\end{align*}
		Letting first $i\to\infty$ and then $K\to0$, \eqref{D} follows. To estimate the second term in \eqref{C}, we note that
		\begin{align*}
			&\Big|\Big\{\big|I_\mu(|u_i|^{\p}\chi_{\B{0}{R}})|u_i|^{\p}-I_\mu(|u|^{\p}\chi_{\B{0}{R}})|u|^{\p}\big|\ge2\lambda\Big\}\cap\B{0}{R}\Big|\\
			&\le\Big|\Big\{\big|I_\mu(|u_i|^{\p}\chi_{\B{0}{R}})-I_\mu(|u|^{\p}\chi_{\B{0}{R}})\big|\,|u_i|^{\p}\ge\lambda\Big\}\cap\B{0}{R}\Big|\\
			&\quad+\Big|\Big\{I_\mu(|u|^{\p}\chi_{\B{0}{R}})\,\big||u_i|^{\p}-|u|^{\p}\big|\ge\lambda\Big\}\cap\B{0}{R}\Big| .
		\end{align*}
		For the first term, let $M_1>0$. Then
		\begin{align*}
			&\Big|\Big\{\big|I_\mu(|u_i|^{\p}\chi_{\B{0}{R}})-I_\mu(|u|^{\p}\chi_{\B{0}{R}})\big|\,|u_i|^{\p}\ge\lambda\Big\}\cap\B{0}{R}\Big|\\
			&\le\Big|\Big\{\big|I_\mu(|u_i|^{\p}\chi_{\B{0}{R}})-I_\mu(|u|^{\p}\chi_{\B{0}{R}})\big|\ge\frac{\lambda}{M_1}\Big\}\cap\B{0}{R}\Big|+\frac{1}{M_1}\int_{\B{0}{R}}|u_i|^{\p}\,dx .
		\end{align*}
		By \eqref{D}, the first term tends to zero as $i\to\infty$ for every fixed $M_1$, and $\int_{\B{0}{R}}|u_i|^{\p}\,dx\le C$ since $\{u_i\}$ is bounded in $L^{p^*}(\R^N)$. Letting $M_1\to\infty$, the first term tends to zero. For the second term, let $M_2>0$. Then
		\begin{align*}
			&\Big|\Big\{I_\mu(|u|^{\p}\chi_{\B{0}{R}})\,\big||u_i|^{\p}-|u|^{\p}\big|\ge\lambda\Big\}\cap\B{0}{R}\Big|\\
			&\le\Big|\Big\{\big||u_i|^{\p}-|u|^{\p}\big|\ge\frac{\lambda}{M_2}\Big\}\cap\B{0}{R}\Big|+\frac{1}{M_2}\int_{\B{0}{R}}I_\mu(|u|^{\p}\chi_{\B{0}{R}})\,dx .
		\end{align*}
		Since $u_i\to u$ a.e., the first term tends to zero as $i\to\infty$; by Proposition \ref{Hardy} (in the form \eqref{HLSop}), $I_\mu(|u|^{\p}\chi_{\B{0}{R}})\in L^{\frac{2N}{\mu}}(\R^N)\subset L^1(\B{0}{R})$, so letting $M_2\to\infty$ the second term tends to zero. Hence the second term in \eqref{C} tends to zero as $i\to\infty$, for every fixed $R$ and $\lambda$. Letting $i\to\infty$ and then $R\to\infty$ in \eqref{C}, we conclude that $I_\mu(|u_i|^{\p})|u_i|^{\p}\to I_\mu(|u|^{\p})|u|^{\p}$ in measure on $\R^N$, and the lemma follows.
	\end{proof}
	
	The following lemma is called Lions' second concentration-compactness principle due to \cite[Lemma I.2]{Lions3}.
	\begin{lem}\label{lem2.4}
		Let $\nu$ and $\zeta$ be two bounded nonnegative measures on $\R^N$ satisfying, for some constant $C_0\ge0$,
		\[
		\Big(\int_{\R^N}|\varphi|^q\,\mathrm d\nu\Big)^{\frac1q}\le C_0\Big(\int_{\R^N}|\varphi|^p\,\mathrm d\zeta\Big)^{\frac1p}\qquad\text{for all }\varphi\in C_0^\infty(\R^N),
		\]
		where $p<q\le\infty$. Then there exist an at most countable set $J$ and families $\{x_j\}_{j\in J}$ of distinct points in $\R^N$ and $\{\nu_j\}_{j\in J}$ in $(0,\infty)$ such that
		\[
		\nu=\sum_{j\in J}\nu_j\delta_{x_j},\qquad \zeta\ge C_0^{-p}\sum_{j\in J}\nu_j^{\frac pq}\delta_{x_j}.
		\]
	\end{lem}
	The following result establishes an anisotropic nonlocal analogue of Lions' second concentration-compactness principle (Lemma \ref{lem2.4}), motivated by the nonlocal version obtained in \cite{Gao} for the case $p=2$ in the Euclidean setting.
	\begin{lem}[Anisotropic second concentration-compactness lemma]\label{lem2.5}
		Let $\{u_i\}\subset\D$ be a bounded sequence such that $u_i\rightharpoonup u$ weakly in $\D$, and $u_i(x)\to u(x)$ a.e. in $\R^N$. Assume that the sequence $\{\rho_i\}$ is tight in the sense that for every $\varepsilon>0$ there exists $R>0$ such that
		\[
		\int_{\Bc{0}{R}}\bigg(H^p(\nabla u_i)+\bigg(\int_{\R^N}\frac{|u_i(y)|^{\p}}{H_0(x-y)^{\mu}}\,dy\bigg)|u_i(x)|^{\p}\bigg)\,dx<\varepsilon
		\]
		for sufficiently large $i$. Suppose that
		\[
		H^p(\nabla u_i)\,dx\rightharpoonup\zeta\qquad\text{and}\qquad\bigg(\int_{\R^N}\frac{|u_i(y)|^{\p}}{H_0(x-y)^{\mu}}\,dy\bigg)|u_i(x)|^{\p}\,dx\rightharpoonup\nu
		\]
		weakly in the sense of measures, where $\zeta$ and $\nu$ are bounded nonnegative measures on $\R^N$. Then there exist an at most countable index set $J$, a family of distinct points $\{x_j\}_{j\in J}\subset\R^N$ and families of positive numbers $\{\nu_j\}_{j\in J}$ and $\{\zeta_j\}_{j\in J}$ such that
		\begin{equation}\label{2.8}
			\nu=\bigg(\int_{\R^N}\frac{|u(y)|^{\p}}{H_0(x-y)^{\mu}}\,dy\bigg)|u(x)|^{\p}\,dx+\sum_{j\in J}\nu_j\delta_{x_j}
		\end{equation}
		and
		\begin{equation}\label{2.9}
			\zeta\ge H^p(\nabla u)\,dx+\sum_{j\in J}\zeta_j\delta_{x_j}.
		\end{equation}
		Moreover, for every $j\in J$,
		\begin{equation}\label{2.10}
			\Sm\,\nu_j^{\frac{p}{2\p}}\le\zeta_j .
		\end{equation}
	\end{lem}
	\begin{proof}
		Since $\{u_i\}$ is bounded in $\D$ and $u_i\rightharpoonup u$ in $\D$, we define $v_i:=u_i-u$. Then $\{v_i\}$ is a bounded sequence in $\D$, $v_i\rightharpoonup0$ in $\D$ and $v_i(x)\to0$ a.e. in $\R^N$. By the nonlocal Br\'ezis-Lieb lemma (see \cite[Lemma 2.4]{Gao}, which remains valid in the anisotropic setting by a similar argument), in the sense of measures,
		\[
		\bigg(\int_{\R^N}\frac{|v_i(y)|^{\p}}{H_0(x-y)^{\mu}}\,dy\bigg)|v_i(x)|^{\p}\,dx\rightharpoonup\tilde\nu:=\nu-\bigg(\int_{\R^N}\frac{|u(y)|^{\p}}{H_0(x-y)^{\mu}}\,dy\bigg)|u(x)|^{\p}\,dx .
		\]
		Moreover, since $\{H^p(\nabla v_i)\}$ is bounded in $L^1(\R^N)$, up to a subsequence,
		\[
		H^p(\nabla v_i)\,dx\rightharpoonup\tilde\zeta
		\]
		weakly in the sense of measures, for some bounded nonnegative measure $\tilde\zeta$ on $\R^N$.
		By the tightness of $\{\rho_i\}$ and the nonlocal Br\'ezis-Lieb lemma, for every $\varepsilon>0$ there exists $R>0$ such that
		\begin{equation}\label{X}
			\int_{\Bc{0}{R}}\bigg(\int_{\R^N}\frac{|v_i(y)|^{\p}}{H_0(x-y)^{\mu}}\,dy\bigg)|v_i(x)|^{\p}\,dx\le\varepsilon\qquad\text{for all sufficiently large } i .
		\end{equation}
		We first show that for all $\varphi\in C_0^\infty(\R^N)$,
		\[
		\bigg|\int_{\R^N}\bigg(\int_{\R^N}\frac{|\varphi(y)v_i(y)|^{\p}}{H_0(x-y)^{\mu}}\,dy\bigg)|\varphi(x)v_i(x)|^{\p}\,dx-\int_{\R^N}|\varphi(x)|^{2\p}\bigg(\int_{\R^N}\frac{|v_i(y)|^{\p}}{H_0(x-y)^{\mu}}\,dy\bigg)|v_i(x)|^{\p}\,dx\bigg|\longrightarrow0 .
		\]
		Using the tightness estimate, we just need to prove that, for every $M>0$,
		\[
		\begin{aligned}
			&\bigg(\int_{\B{0}{M}}\frac{|\varphi(y)v_i(y)|^{\p}}{H_0(x-y)^{\mu}}\,dy\bigg)|\varphi(x)v_i(x)|^{\p}-|\varphi(x)|^{2\p}\bigg(\int_{\B{0}{M}}\frac{|v_i(y)|^{\p}}{H_0(x-y)^{\mu}}\,dy\bigg)|v_i(x)|^{\p}\\
			&\longrightarrow0\qquad\text{in }L^1(\B{0}{M}).
		\end{aligned}
		\]
		We define
		\[
		A(x,y):=\frac{|\varphi(y)|^{\p}-|\varphi(x)|^{\p}}{H_0(x-y)^{\mu}}\qquad\text{and}\qquad\Psi_i(x):=\bigg(\int_{\R^N}A(x,y)|v_i(y)|^{\p}\,dy\bigg)|\varphi(x)v_i(x)|^{\p}.
		\]
		Choose $R_0>0$ so that $\operatorname{supp}\varphi\subset\B{0}{R_0}$. Then, for $x\in\R^N$,
		\begin{equation}\label{star}
			\int_{\R^N}A(x,y)|v_i(y)|^{\p}\,dy=\int_{\B{0}{R_0}}A(x,y)|v_i(y)|^{\p}\,dy-|\varphi(x)|^{\p}\int_{\Bc{0}{R_0}}\frac{|v_i(y)|^{\p}}{H_0(x-y)^{\mu}}\,dy .
		\end{equation}
		Because $\varphi$ is smooth and $H_0$ is equivalent to the Euclidean norm,
		\[
		\big||\varphi(y)|^{\p}-|\varphi(x)|^{\p}\big|\le c|x-y| ,
		\]
		and therefore, near $x=y$, $|A(x,y)|\le c|x-y|^{1-\mu}$. It follows that, for $\mu>1$, $A(x,\cdot)\in L^r(\B{0}{R_0})$ for every $1\le r<\frac{N}{\mu-1}$; for $0<\mu\le1$, $A(x,\cdot)$ is bounded and hence belongs to every finite $L^r$, as well as $L^\infty$. We claim that
		\[
		\int_{\B{0}{R_0}}A(x,y)|v_i(y)|^{\p}\,dy\longrightarrow0\qquad\text{a.e. } x\in\R^N .
		\]
		Indeed, when $0<\mu\le1$, this holds because $A(x,\cdot)\in L^{\frac{2N}{\mu}}(\B{0}{R_0})$ and $|v_i|^{\p}\rightharpoonup0$ in $L^{\frac{2N}{2N-\mu}}(\R^N)$. When $\mu>1$, this follows by an argument similar to that used in the proof of \eqref{D}. Define
		\[
		A^K(x,y):=A(x,y)\chi_{\Bc{x}{K}}(y)
		\]
		for fixed $x$ and $K>0$. Since $\varphi\in C_0^\infty(\R^N)$, we have $\big||\varphi(y)|^{\p}-|\varphi(x)|^{\p}\big|\le2\|\varphi\|_\infty^{\p}$, and on $\{H_0(x-y)\ge K\}$ we have $H_0(x-y)^{-\mu}\le K^{-\mu}$. Hence $|A^K(x,y)|\le\frac{2\|\varphi\|_\infty^{\p}}{K^\mu}$, and for fixed $K>0$ the right-hand side is finite. Thus $A^K(x,\cdot)\in L^{\frac{2N}{\mu}}(\B{0}{R_0})$, and by weak convergence,
		\[
		\int_{\B{0}{R_0}}A^K(x,y)|v_i(y)|^{\p}\,dy\longrightarrow0 .
		\]
		Now, for a bounded set $D\subset\R^N$,
		\[
		\begin{aligned}
			&\int_D\bigg|\int_{\{y\in\B{0}{R_0}:\ H_0(x-y)<K\}}A(x,y)|v_i(y)|^{\p}\,dy\bigg|\,dx\\
			&\le C\int_{\B{0}{R_0}}|v_i(y)|^{\p}\Big(\int_{\{H_0(x-y)<K\}}H_0(x-y)^{1-\mu}\,dx\Big)\,dy\\
			&\le CK^{N+1-\mu}\int_{\B{0}{R_0}}|v_i(y)|^{\p}\,dy\le C_{R_0}K^{N+1-\mu}\longrightarrow0
		\end{aligned}
		\]
		as $K\to0$, because $0<\mu<N$. For $t>0$,
		\[
		\bigg|\bigg\{x\in D:\ \bigg|\int_{\B{0}{R_0}}A(x,y)|v_i(y)|^{\p}\,dy\bigg|>2t\bigg\}\bigg|\le\frac{CK^{N+1-\mu}}{t}+o_i(1).
		\]
		First let $i\to\infty$ and then $K\to0$; we conclude that
		\[
		\int_{\B{0}{R_0}}A(x,y)|v_i(y)|^{\p}\,dy\longrightarrow0\qquad\text{in measure in }D .
		\]
		Since $D$ is an arbitrary bounded set, we obtain convergence locally in measure, i.e.\ (up to a subsequence)
		\[
		\int_{\B{0}{R_0}}A(x,y)|v_i(y)|^{\p}\,dy\longrightarrow0\qquad\text{a.e. in }\R^N .
		\]
		On the other hand, using Lemma \ref{lem3.ae} together with \eqref{X}, we get
		\[
		\bigg(\int_{\R^N}\frac{|v_i(y)|^{\p}}{H_0(x-y)^{\mu}}\,dy\bigg)|v_i(x)|^{\p}\longrightarrow0\qquad\text{as }i\to\infty,\ \text{for a.e. }x\in\R^N .
		\]
		Combining this with \eqref{star}, it follows that $\Psi_i(x)\to0$ a.e. in $\R^N$.
		If $\mu>2$, we choose $q>\frac{2N}{\mu}$ such that $\frac1q=\frac{2N-\mu}{2N}+\frac{\mu-1}{N}-1$ (here $q=\frac{2N}{\mu-2}$). Since $|A(x,y)|\le CH_0(x-y)^{1-\mu}$, by the Hardy-Littlewood-Sobolev inequality,
		\[
		\begin{aligned}
			\bigg(\int_{\B{0}{M}}\bigg(\int_{\B{0}{R_0}}A(x,y)|v_i(y)|^{\p}\,dy\bigg)^q\,dx\bigg)^{\frac1q}&\le C\Big(\int_{\R^N}|v_i(y)|^{p^*}\,dy\Big)^{\frac{2N-\mu}{2N}}\\
			&=C\|v_i\|^{\p}_{L^{p^*}(\R^N)}\le C .
		\end{aligned}
		\]
		If $\mu\le1$, we have $A(x,\cdot)\in L^\infty(\B{0}{R_0})$. For any $q > \frac{2N}{\mu}$, using H\"older's inequality,
		\[
		\bigg(\int_{\B{0}{M}}\bigg(\int_{\B{0}{R_0}}A(x,y)|v_i(y)|^{\p}\,dy\bigg)^q\,dx\bigg)^{\frac1q}\le C\bigg(\int_{\B{0}{M}}\bigg(\int_{\B{0}{R_0}}|v_i(y)|^{\p}\,dy\bigg)^q\,dx\bigg)^{\frac1q}\le C .
		\]
		If $1<\mu\le2$, since $x\in\B{0}{M}$ and $y\in\B{0}{R_0}$, we have $H_0(x-y)\le M+R_0$ and
		\[
		|A(x,y)|\le CH_0(x-y)^{1-\mu},\qquad\mu>1 .
		\]
		We denote
		\[
		k_{M,R_0}(x):=H_0(x)^{1-\mu}\chi_{\B{0}{M+R_0}}(x).
		\]
		For every $a$ satisfying $1\le a<\frac{N}{\mu-1}$, we have $k_{M,R_0}\in L^a(\R^N)$. By Young's convolution inequality,
		\[
		\big\|k_{M,R_0}*|v_i|^{\p}\big\|_{L^q}\le\|k_{M,R_0}\|_{L^a}\big\||v_i|^{\p}\big\|_{L^r},\qquad\text{where } 1+\frac1q=\frac1a+\frac1r .
		\]
		We choose $q>\frac{2N}{\mu}$ and $a<\frac{N}{\mu-1}$ satisfying the above relation. Since $\frac1r=\frac{2N-\mu}{2N}=1-\frac{\mu}{2N}$, we have $1+\frac1q=\frac1a+1-\frac{\mu}{2N}$, that is,
		\[
		\frac1q=\frac1a-\frac{\mu}{2N}.
		\]
		We require $q>\frac{2N}{\mu}$, it is equivalent to $0<\frac1q<\frac{\mu}{2N}$, and then $\frac1a=\frac1q+\frac{\mu}{2N}<\frac{\mu}{N}$. We therefore need
		\[
		\max\Big\{\frac{\mu-1}{N},\frac{\mu}{2N}\Big\}<\frac1a<\frac{\mu}{N}.
		\]
		For $1<\mu\le2$ we have $\frac{\mu}{2N}\ge\frac{\mu-1}{N}$. Hence it is enough to choose $\frac{\mu}{2N}<\frac1a<\frac{\mu}{N}$. This interval is nonempty, also $a>1$ because $\mu<N$. With this choice, $\frac1q=\frac1a-\frac{\mu}{2N}$ satisfies $0<\frac1q<\frac{\mu}{2N}$, and therefore $q>\frac{2N}{\mu}$. (For example, $a=\frac{3N}{2\mu}$ and $q=\frac{6N}{\mu}$.)
		
		Hence, combining all the three cases, we have
		\begin{equation}\label{I1}
			\bigg\|\int_{\B{0}{R_0}}A(\cdot,y)|v_i(y)|^{\p}\,dy\bigg\|_{L^q(\B{0}{M})}\le C\qquad\text{uniformly in } i .
		\end{equation}
		Next, by H\"older's inequality,
		\[
		\int_{\Bc{0}{R_0}}\frac{|v_i(y)|^{\p}}{H_0(x-y)^{\mu}}\,dy\le\|v_i\|^{\p}_{L^{p^*}(\R^N)}\Big(\int_{\Bc{0}{R_0}}\frac{dy}{H_0(x-y)^{2N}}\Big)^{\frac{\mu}{2N}} .
		\]
		For $x\in\B{0}{M}$ and $R_0$ sufficiently large so that $R_0>M$ (this is possible, since $R_0$ only needs to satisfy $\operatorname{supp}\varphi\subset\B{0}{R_0}$), we have $H_0(x-y)\ge H_0(y)-M$ for $y\in\Bc{0}{R_0}$. Therefore,
		\begin{align}
			&\bigg[\int_{\B{0}{M}}\bigg(|\varphi(x)|^{\p}\int_{\Bc{0}{R_0}}\frac{|v_i(y)|^{\p}}{H_0(x-y)^{\mu}}\,dy\bigg)^q\,dx\bigg]^{\frac1q}\nonumber\\
			&\le C\bigg[\int_{\B{0}{M}}\bigg(|\varphi(x)|^{\p}\Big(\int_{\Bc{0}{R_0}}\frac{dy}{H_0(x-y)^{2N}}\Big)^{\frac{\mu}{2N}}\bigg)^q\,dx\bigg]^{\frac1q}\nonumber\\
			&\le C_\varphi\bigg[\int_{\B{0}{M}}\Big(\int_{\Bc{0}{R_0}}\frac{dy}{(H_0(y)-M)^{2N}}\Big)^{\frac{\mu q}{2N}}\,dx\bigg]^{\frac1q}\le C_\varphi .\label{I11}
		\end{align}
		Combining \eqref{I1}, \eqref{I11} and \eqref{star}, we have
		\[
		\bigg(\int_{\B{0}{M}}\bigg|\int_{\R^N}A(x,y)|v_i(y)|^{\p}\,dy\bigg|^q\,dx\bigg)^{\frac1q}\le C_\varphi .
		\]
		Now set $\alpha:=\frac{\mu q-2N}{2N+2Nq-\mu q}>0$. By H\"older's inequality,
		\[
		\begin{aligned}
			\int_{\B{0}{M}}|\Psi_i(x)|^{1+\alpha}\,dx&\le\bigg(\int_{\B{0}{M}}\bigg|\int_{\R^N}A(x,y)|v_i(y)|^{\p}\,dy\bigg|^q\,dx\bigg)^{\frac{1+\alpha}{q}}\\
			&\quad\times\bigg(\int_{\B{0}{M}}|\varphi v_i|^{p^*}\,dx\bigg)^{\frac{(2N-\mu)(1+\alpha)}{2N}}\le C_\varphi .
		\end{aligned}
		\]
		Therefore, since $\Psi_i=0$ outside $\B{0}{M}$, $\Psi_i\to0$ a.e. and $\{\Psi_i\}$ is bounded in $L^{1+\alpha}(\B{0}{M})$, Vitali's convergence theorem gives
		\[
		\int_{\R^N}\Psi_i(x)\,dx\longrightarrow0 .
		\]
		For every $\varphi\in C_0^\infty(\R^N)$, by \eqref{hls},
		\begin{equation}\label{2.22}
			\Sm\bigg(\int_{\R^N}\bigg(\int_{\R^N}\frac{|\varphi(y)v_i(y)|^{\p}}{H_0(x-y)^{\mu}}\,dy\bigg)|\varphi(x)v_i(x)|^{\p}\,dx\bigg)^{\frac{p}{2\p}}\le\int_{\R^N}H^p(\nabla(\varphi v_i))\,dx .
		\end{equation}
		Since $H(\varphi\nabla v_i)=|\varphi|H(\nabla v_i)$, $H(v_i\nabla\varphi)=|v_i|H(\nabla\varphi)$ and $|H(\xi)-H(\eta)|\le H(\xi-\eta)$, with $\xi=\nabla(\varphi v_i)$ and $\eta=\varphi\nabla v_i$, using $\xi-\eta=v_i\nabla\varphi$ we directly obtain
		\[
		\big|H(\nabla(\varphi v_i))-H(\varphi\nabla v_i)\big|\le H(v_i\nabla\varphi),\qquad\text{i.e.}\qquad\big|H(\nabla(\varphi v_i))-|\varphi|H(\nabla v_i)\big|\le|v_i|H(\nabla\varphi).
		\]
		Using $|a^p-b^p|\le C_p(a^{p-1}+b^{p-1})|a-b|$ for $a,b\ge0$, we get
		\begin{align*}
			\big|H^p(\nabla(\varphi v_i))-|\varphi|^pH^p(\nabla v_i)\big|
			&\le C_p\Big(H^{p-1}(\nabla(\varphi v_i))+|\varphi|^{p-1}H^{p-1}(\nabla v_i)\Big)\big|H(\nabla(\varphi v_i))-|\varphi|H(\nabla v_i)\big|\\
			&\le C_p\Big(H^{p-1}(\nabla(\varphi v_i))+|\varphi|^{p-1}H^{p-1}(\nabla v_i)\Big)|v_i|H(\nabla\varphi)\\
			&\le C_p\Big(|\varphi|^{p-1}H^{p-1}(\nabla v_i)+|v_i|^{p-1}H^{p-1}(\nabla\varphi)+|\varphi|^{p-1}H^{p-1}(\nabla v_i)\Big)|v_i|H(\nabla\varphi)\\
			&\le C\Big(|v_i|^pH^p(\nabla\varphi)+|\varphi|^{p-1}H^{p-1}(\nabla v_i)|v_i|H(\nabla\varphi)\Big).
		\end{align*}
		Therefore,
		\begin{align*}
			&\bigg|\int_{\R^N}H^p(\nabla(\varphi v_i))\,dx-\int_{\R^N}|\varphi|^pH^p(\nabla v_i)\,dx\bigg|\\
			&\le C\int_{\R^N}|v_i|^pH^p(\nabla\varphi)\,dx+C\int_{\R^N}|\varphi|^{p-1}H^{p-1}(\nabla v_i)|v_i|H(\nabla\varphi)\,dx\\
			&\le C\int_{\R^N}|v_i|^pH^p(\nabla\varphi)\,dx +C\Big(\int_{\R^N}|v_i|^pH^p(\nabla\varphi)\,dx\Big)^{\frac1p}\Big(\int_{\R^N}|\varphi|^pH^p(\nabla v_i)\,dx\Big)^{\frac{p-1}{p}}\\
			&\le C\int_{\R^N}|v_i|^pH^p(\nabla\varphi)\,dx+C\Big(\int_{\R^N}|v_i|^pH^p(\nabla\varphi)\,dx\Big)^{\frac1p}.
		\end{align*}
		Let $\Omega$ be a bounded domain such that $\operatorname{supp}\varphi\subset\Omega$, then the compact embedding $W^{1,p}(\Omega)\hookrightarrow L^p(\Omega)$ implies that the right-hand side tends to $0$. Passing to the limit in \eqref{2.22} and using $\int_{\R^N} \Psi_i dx \to 0$, we obtain, for $\varphi\in C_0^\infty(\R^N)$,
		\[
		\Sm\Big(\int_{\R^N}|\varphi|^{2\p}\,\mathrm d\tilde\nu\Big)^{\frac{p}{2\p}}\le\int_{\R^N}|\varphi|^p\,\mathrm d\tilde\zeta .
		\]
		Applying Lemma \ref{lem2.4} with $q=2\p>p$ and $C_0=\Sm^{-1/p}$, there exist an at most countable set $J$, distinct points $\{x_j\}_{j\in J}\subset\R^N$ and positive numbers $\{\nu_j\}_{j\in J}$ such that
		\[
		\tilde\nu=\sum_{j\in J}\nu_j\delta_{x_j}.
		\]
		Recalling the definition of $\tilde\nu$, we obtain \eqref{2.8}.
		
		It remains to prove \eqref{2.9} and \eqref{2.10}. We argue as in \cite[proof of Lemma I.1]{Lions3}, applying \eqref{hls} to $\varphi u_i$ instead of $\varphi v_i$. Let $\varphi\in C_0^\infty(\R^N)$. By \eqref{hls},
		\begin{equation}\label{L1}
			\Sm\bigg(\int_{\R^N}\int_{\R^N}\frac{|\varphi(x)u_i(x)|^{\p}|\varphi(y)u_i(y)|^{\p}}{H_0(x-y)^{\mu}}\,dx\,dy\bigg)^{\frac{p}{2\p}}\le\int_{\R^N}H^p(\nabla(\varphi u_i))\,dx .
		\end{equation}
		Since $H(\nabla(\varphi u_i))\le|\varphi|H(\nabla u_i)+|u_i|H(\nabla\varphi)$, Minkowski's inequality gives
		\[
		\Big(\int_{\R^N}H^p(\nabla(\varphi u_i))\,dx\Big)^{\frac1p}\le\Big(\int_{\R^N}|\varphi|^pH^p(\nabla u_i)\,dx\Big)^{\frac1p}+\Big(\int_{\R^N}|u_i|^pH^p(\nabla\varphi)\,dx\Big)^{\frac1p}.
		\]
		As $i\to\infty$, the first term on the right tends to $\big(\int_{\R^N}|\varphi|^p\,\mathrm d\zeta\big)^{1/p}$, and, since $u_i\to u$ in $L^p_{\rm loc}(\R^N)$ by the Rellich-Kondrachov theorem, the second one tends to $\big(\int_{\R^N}|u|^pH^p(\nabla\varphi)\,dx\big)^{1/p}$. For the left-hand side of \eqref{L1}, we apply the nonlocal Br\'ezis-Lieb lemma to $\varphi u_i\to\varphi u$ a.e. (note that $\varphi u_i-\varphi u=\varphi v_i$) and then the convergence $\int_{\R^N}\Psi_i\,dx\to0$ proved above,
		\begin{align*}
			\int_{\R^N}\int_{\R^N}\frac{|\varphi(x)u_i(x)|^{\p}|\varphi(y)u_i(y)|^{\p}}{H_0(x-y)^{\mu}}\,dx\,dy
			&=\int_{\R^N}\int_{\R^N}\frac{|\varphi(x)u(x)|^{\p}|\varphi(y)u(y)|^{\p}}{H_0(x-y)^{\mu}}\,dx\,dy\\
			&\quad+\int_{\R^N}|\varphi(x)|^{2\p}\bigg(\int_{\R^N}\frac{|v_i(y)|^{\p}}{H_0(x-y)^{\mu}}\,dy\bigg)|v_i(x)|^{\p}\,dx+o_i(1)\\
			&\longrightarrow\int_{\R^N}\int_{\R^N}\frac{|\varphi(x)u(x)|^{\p}|\varphi(y)u(y)|^{\p}}{H_0(x-y)^{\mu}}\,dx\,dy+\int_{\R^N}|\varphi|^{2\p}\,\mathrm d\tilde\nu\\
			&\ge\int_{\R^N}|\varphi|^{2\p}\,\mathrm d\tilde\nu=\sum_{j\in J}|\varphi(x_j)|^{2\p}\nu_j .
		\end{align*}
		Hence, passing to the limit in \eqref{L1},
		\begin{equation}\label{L2}
			\Sm^{\frac1p}\Big(\sum_{j\in J}|\varphi(x_j)|^{2\p}\nu_j\Big)^{\frac{1}{2\p}}\le\Big(\int_{\R^N}|\varphi|^p\,\mathrm d\zeta\Big)^{\frac1p}+\Big(\int_{\R^N}|u|^pH^p(\nabla\varphi)\,dx\Big)^{\frac1p}\qquad\text{for all }\varphi\in C_0^\infty(\R^N).
		\end{equation}
		Fix $j\in J$. Let $\varphi\in C_0^\infty(\R^N)$ satisfy $0\le\varphi\le1$, $\varphi(0)=1$ and $\operatorname{supp}\varphi\subset\B{0}{1}$, and apply \eqref{L2} with $\varphi_\varepsilon(x):=\varphi\big((x-x_j)/\varepsilon\big)$, $\varepsilon>0$. Since $\varphi_\varepsilon(x_j)=1$, $0\le\varphi_\varepsilon\le1$ and $\operatorname{supp}\varphi_\varepsilon\subset\B{x_j}{\varepsilon}$, we get
		\[
		\Sm^{\frac1p}\nu_j^{\frac{1}{2\p}}\le\zeta\big(\B{x_j}{\varepsilon}\big)^{\frac1p}+\Big(\int_{\B{x_j}{\varepsilon}}|u|^pH^p(\nabla\varphi_\varepsilon)\,dx\Big)^{\frac1p}.
		\]
		Now, by rescaling and H\"older's inequality, we have
		\[
		\int_{\B{x_j}{\varepsilon}}|u|^pH^p(\nabla\varphi_\varepsilon)\,dx\le C\varepsilon^{-p}\big|\B{x_j}{\varepsilon}\big|^{\frac pN}\Big(\int_{\B{x_j}{\varepsilon}}|u|^{p^*}\,dx\Big)^{\frac{p}{p^*}}=C\Big(\int_{\B{x_j}{\varepsilon}}|u|^{p^*}\,dx\Big)^{\frac{p}{p^*}}\longrightarrow0
		\]
		as $\varepsilon\to0$, because $u\in L^{p^*}(\R^N)$. Since $\zeta(\B{x_j}{\varepsilon})\to\zeta(\{x_j\})$ as $\varepsilon\to0$, we obtain
		\[
		\Sm\,\nu_j^{\frac{p}{2\p}}\le\zeta(\{x_j\})=:\zeta_j ,
		\]
		which is \eqref{2.10}. This implies that $\zeta_j>0$ for all $j\in J$, and thus
		\[
		\zeta\ge\sum_{j\in J}\zeta_j\delta_{x_j}=:\zeta_1 .
		\]
		Moreover, by the weak convergence $u_i\rightharpoonup u$ in $\D$ and the weak lower semicontinuity of $w\mapsto\int_{\R^N}\varphi H^p(\nabla w)\,dx$ for $0\le\varphi\in C_0(\R^N)$, we also have $\zeta\ge H^p(\nabla u)\,dx$. Since $H^p(\nabla u)\,dx$ and $\zeta_1$ are orthogonal, \eqref{2.9} is proved.
	\end{proof}
	
	\begin{proof}[Proof of Theorem \ref{thm1}]
		Let $\{\tilde u_i\}$ be a minimizing sequence for \eqref{1.12}, and let $\{u_i\}$ be the sequence obtained from it by the dilation with $\sigma_i$ and the translation by $w_i$ constructed earlier. By \eqref{invariance}, $\{u_i\}$ is still a minimizing sequence. By \eqref{2.0}, the vanishing case of Lemma \ref{lem2.1} does not occur and by Lemma \ref{lem2.2}, the dichotomy case does not occur either. Hence the concentration case holds and after the translation, \eqref{2.5} is satisfied. Since $\int_{\R^N}\rho_i\,dx=L_i\to L$, \eqref{2.5} gives, for every $\varepsilon>0$, some $R>0$ such that
		\[
		\int_{\B{0}{R}}\rho_i(x)\,dx\ge L-2\varepsilon\qquad\text{for all sufficiently large } i .
		\]
		Passing to a subsequence, $u_i\rightharpoonup u$ weakly in $\D$, $u_i\to u$ a.e. in $\R^N$, and, since both terms of $\rho_i$ are bounded in $L^1(\R^N)$,
		\[
		H^p(\nabla u_i)\,dx\rightharpoonup\zeta\qquad\text{and}\qquad\bigg(\int_{\R^N}\frac{|u_i(y)|^{\p}}{H_0(x-y)^{\mu}}\,dy\bigg)|u_i(x)|^{\p}\,dx\rightharpoonup\nu
		\]
		weakly in the sense of measures.
		Let $\varphi\in C_0(\R^N)$ with $0\le\varphi\le1$ and $\varphi=1$ in $\B{0}{R}$. Then
		\[
		\int_{\R^N}\mathrm d\zeta+\int_{\R^N}\mathrm d\nu\ge\int_{\R^N}\varphi\,\mathrm d\zeta+\int_{\R^N}\varphi\,\mathrm d\nu
		=\lim_{i\to\infty}\int_{\R^N}\varphi\,\rho_i\,dx\ge\limsup_{i\to\infty}\int_{\B{0}{R}}\rho_i\,dx\ge L-2\varepsilon .
		\]
		Letting $\varepsilon\to0$, we get $\zeta(\R^N)+\nu(\R^N)\ge L$. On the other hand, by the weak convergence, $\zeta(\R^N)\le\liminf_{i\to\infty}\int_{\R^N}H^p(\nabla u_i)\,dx=\Sm$ and $\nu(\R^N)\le1$. Since $L=\Sm+1$,
		\begin{equation}\label{2.11}
			\zeta(\R^N)=\Sm\qquad\text{and}\qquad\nu(\R^N)=1 .
		\end{equation}
		 By \eqref{2.5}, the sequence $\{\rho_i\}$ is tight, so $\{u_i\}$ satisfies the assumptions of Lemma \ref{lem2.5} (whose proof relies on Lemmas \ref{lem3.ae} and \ref{lem2.4}). Hence \eqref{2.8}-\eqref{2.10} hold.
		
		Let
		\[
		\beta:=\int_{\R^N}\int_{\R^N}\frac{|u(x)|^{\p}|u(y)|^{\p}}{H_0(x-y)^{\mu}}\,dx\,dy .
		\]
		By \eqref{2.8} and \eqref{2.11}, $\sum_{j\in J}\nu_j=1-\beta$. In particular $\beta\le1$. Suppose that $\beta<1$. By \eqref{2.9} and \eqref{2.11}, $\int_{\R^N}H^p(\nabla u)\,dx+\sum_{j\in J}\zeta_j\le\Sm$. Using \eqref{2.10} and $\sum_jt_j^{s}\ge(\sum_jt_j)^{s}$ for $s=\frac{p}{2\p}\in(0,1)$, we get
		\begin{equation}\label{2.14}
			\int_{\R^N}H^p(\nabla u)\,dx\le\Sm\Big(1-\sum_{j\in J}\nu_j^{\frac{p}{2\p}}\Big)\le\Sm\Big(1-\Big(\sum_{j\in J}\nu_j\Big)^{\frac{p}{2\p}}\Big)=\Sm\Big(1-(1-\beta)^{\frac{p}{2\p}}\Big).
		\end{equation}
		On the other hand, by \eqref{hls},
		\begin{equation}\label{2.15}
			\int_{\R^N}H^p(\nabla u)\,dx\ge\Sm\,\beta^{\frac{p}{2\p}} .
		\end{equation}
		Since $\beta^{\frac{p}{2\p}}+(1-\beta)^{\frac{p}{2\p}}>1$ for $0<\beta<1$, \eqref{2.14} and \eqref{2.15} imply $\beta=0$. Then $u=0$, $\sum_{j}\nu_j=1$, and all the inequalities in \eqref{2.14} are equalities. In particular $\sum_j\nu_j^{\frac{p}{2\p}}=\big(\sum_j\nu_j\big)^{\frac{p}{2\p}}$. Since $(t_1+t_2)^{\frac{p}{2\p}}<t_1^{\frac{p}{2\p}}+t_2^{\frac{p}{2\p}}$ for $t_1,t_2>0$, $J$ consists of a single point $x_0$. By \eqref{2.8}, $\nu=\delta_{x_0}$, and, by \eqref{2.9}-\eqref{2.11}, $\zeta=\Sm\delta_{x_0}$. The weak convergence of measures gives
		\[
		\liminf_{i\to\infty}\int_{\B{x_0}{1}}\rho_i(x)\,dx\ge\nu\big(\B{x_0}{1}\big)=1,
		\]
		which contradicts \eqref{2.0}. Hence $\beta=1$ and $\int_{\R^N}H^p(\nabla u)\,dx\ge\Sm$. 
		By the weak lower semicontinuity of the norm gives $\int_{\R^N}H^p(\nabla u)\,dx\le\Sm$. Hence $u$ is a minimizer for \eqref{1.12} and we conclude that $u_i\to u$ strongly in $\D$. This proves Theorem \ref{thm1}, with $y_i:=\sigma_iw_i$.
	\end{proof}
	
	\section{Asymptotic behavior: proof of Theorem \ref{thm1.2}}
	\label{sec4}
	In this section, we establish asymptotic estimates for positive weak solutions of a class of quasilinear equations involving the anisotropic $p$-Laplacian, and then apply them to the critical anisotropic Choquard equation \eqref{1.2}. More precisely, we consider
	\begin{equation}\label{3.1}
		\left\{
		\begin{aligned}
			-\Delta_p^H u &= V(x)u^{p-1}
			&&\text{in }\mathbb R^N,\\
			u&\in D^{1,p}(\mathbb R^N),\quad u\geq0
			&&\text{in }\mathbb R^N,
		\end{aligned}
		\right.
	\end{equation}
	where $0\leq V\in L^{N/p}(\mathbb R^N)$. We first establish the local integrability and boundedness of solutions of \eqref{3.1} in Lemma \ref{lem3.1}, and then derive a preliminary decay estimate in Lemma \ref{lem3.2}. The proofs rely on a De Giorgi-Moser iteration scheme \cite{Moser} adapted to the anisotropic $p$-Laplacian. In Lemmas \ref{lem3.3}-\ref{lem3.6} we construct barriers and use the comparison principle of Proposition \ref{prop2.ecp} to obtain the sharp decay, and in Lemma \ref{lem4.7} we derive the gradient estimates. Finally, we apply these results to \eqref{1.2} with $V$ given by \eqref{V}.
	
	\begin{lem}[Local integrability and boundedness]
		\label{lem3.1}
		Let $u$ be a nonnegative weak solution of \eqref{3.1} with
		$0\leq V\in L^{N/p}(\mathbb R^N)$. Then:
		\begin{enumerate}
			\item[(i)] $u\in L^r_{\mathrm{loc}}(\mathbb R^N)$ for every
			$0<r<\infty$;
			
			\item[(ii)] if $V\in L^t_{\mathrm{loc}}(\mathbb R^N)$ for some
			$t>N/p$, then $u\in L^\infty_{\mathrm{loc}}(\mathbb R^N)$.
		\end{enumerate}
	\end{lem}
	
	\begin{proof}
		Let $\Omega\subset\R^N$ be a bounded domain. For $q\ge1$ and $k>0$ define
		\[
		F(t)= \left\{
		\begin{aligned}
			&t^q,  \quad&& \text{ if } 0\le t\le k,\\
			&qk^{q-1}t-(q-1)k^q, \quad && \text{ if }  t\ge k,
		\end{aligned}
		\right.
		\qquad G(t):=F(t)[F'(t)]^{p-1}.
		\]
		Then $G$ is Lipschitz on $[0,\infty)$, piecewise $C^1$ with a single corner at $t=k$, and
		\[
		G'(t)=\left\{
		\begin{aligned}
			&\tfrac{(q-1)p+1}{q}\,[F'(t)]^p, \quad && \text{if } 0\le t< k,\\
			&[F'(t)]^p, \quad && \text{ if } t>k.
		\end{aligned} \right.
		\]
		Since $(q-1)p+1-q=(q-1)(p-1)\ge0$ and $k\le t$ in the second case, we obtain
		\begin{equation}\label{3.2}
			G'(t)\ge [F'(t)]^p
			\qquad\text{and}\qquad
			t^{p-1}G(t)\le q^{p-1}[F(t)]^p\qquad\text{for } t\ge0 .
		\end{equation}
		Let $\eta\in C_0^\infty(\Omega)$ be a cut-off function of the form \eqref{cutoff}, to be specified later, and take $\varphi=\eta^p G(u)$ as a test function in \eqref{3.1}. By \eqref{struct},
		\[
		\int_\Omega \eta^p G'(u)H^p(\nabla u)\, dx+ p\int_\Omega \eta^{p-1}G(u)H^{p-1}(\nabla u)\langle\nabla H(\nabla u),\nabla\eta\rangle\, dx= \int_\Omega	V u^{p-1}\eta^p G(u)\,dx.
		\]
		Using \eqref{3.2}, property \ref{P5} and Young's inequality, we deduce
		\begin{align*}
			\int_\Omega \eta^p[F'(u)]^pH^p(\nabla u)\,dx &\le p\int_\Omega \eta^{p-1} F(u) [F'(u)]^{p-1} H^{p-1}(\nabla u) H(\nabla\eta)\, dx + q^{p-1}\int_\Omega	V[\eta F(u)]^p\,dx \\
			&\le \frac12 \int_\Omega \eta^p[F'(u)]^pH^p(\nabla u)\,dx+ C \int_\Omega
			[F(u)H(\nabla\eta)]^p\,dx + q^{p-1} \int_\Omega V[\eta F(u)]^p\,dx .
		\end{align*}
		Since $H(\nabla(\eta F(u)))\le\eta F'(u)H(\nabla u)+F(u)H(\nabla\eta)$, the anisotropic Sobolev inequality \eqref{1.3} yields
		\begin{equation}\label{3.4}
			\left(\int_\Omega|\eta F(u)|^{p^*}\,dx\right)^{\frac{p}{p^*}}
			\le C \int_\Omega [F(u)H(\nabla\eta)]^p\,dx + C q^{p-1} \int_\Omega V[\eta F(u)]^p\,dx ,
		\end{equation}
		with $C$ independent of $q$ and $k$.
		
		By H\"older's inequality, $\int_\Omega V[\eta F(u)]^p\le\|V\|_{L^{N/p}(\operatorname{supp}\eta)}\|\eta F(u)\|^p_{L^{p^*}}$. Fix $r<\infty$ and choose $j_0\in\mathbb N$ with $p\chi^{j_0+1}\ge r$, where $\chi:=\frac{p^*}{p}=\frac{N}{N-p}$. Given $x_0\in\Omega$, choose $R>0$ so small that $\B{x_0}{2R}\subset\subset\Omega$ and
		\[
		C\chi^{j_0(p-1)}\|V\|_{L^{N/p}(\B{x_0}{2R})}<\frac12 .
		\]
		For $\operatorname{supp}\eta\subset\B{x_0}{2R}$ and $q\le \chi^{j_0}$, and letting $k\to\infty$ in \eqref{3.4}, we obtain
		\begin{equation}\label{3.5}
			\left(\int_\Omega\eta^{p^*}u^{qp^*}\,dx\right)^{\frac{p}{p^*}}\le C\int_\Omega
			H^p(\nabla\eta)\, u^{qp}\,dx.
		\end{equation}
	 Let $R\le \bar R< R'\le2R$, and choose $\eta$ with $\eta\equiv1$ in $\B{x_0}{\bar R}$,
		$\eta\equiv0$ outside $\B{x_0}{R'}$, $0\le\eta\le1$ and $H(\nabla\eta) \le \frac{2}{R'-\bar R}$.
		Then \eqref{3.5} gives
		\[
		\|u\|_{L^{qp^*}(\B{x_0}{\bar R})}\le \left(\frac{C}{R'-\bar R} \right)^{\frac1q} \|u\|_{L^{qp}(\B{x_0}{R'})}.
		\]
		Let $r_j=R+\frac{R}{2^{j}}$, $j\ge1$. Choosing $R'=r_j$, $\bar R=r_{j+1}$ and $q=\chi^j$, $1\le j\le j_0$, we get
		\[
		\|u\|_{L^{p\chi^{j+1}}(\B{x_0}{r_{j+1}})}
		\le \left( \frac{C2^{j+1}}{R} \right)^{\frac1{\chi^j}}
		\|u\|_{L^{p\chi^j}(\B{x_0}{r_j})},
		\]
		and iterating (note $p\chi=p^*$),
		\[
		\|u\|_{L^{p\chi^{j_0+1}}(\B{x_0}{R})}\le
		C^{\sum_{k=1}^{j_0}\frac{1}{\chi^k}}\, 2^{\sum_{k=1}^{j_0} \frac{k+1}{\chi^k}}\, R^{-\sum_{k=1}^{j_0}\frac1{\chi^k}} \|u\|_{L^{p^*}(\B{x_0}{2R})}.
		\]
		Since $\sum_{k\ge1}\chi^{-k}=\frac{N-p}{p}$ and $\sum_{k\ge1}k\chi^{-k}<\infty$, we conclude that $\|u\|_{L^r(\B{x_0}{R})}\le C(r,R)\|u\|_{L^{p^*}(\R^N)}$. A finite covering argument gives $u\in L^r(\Omega)$. Since $r$ and $\Omega$ are arbitrary, (i) follows.
		
		Assume now $V\in L^t_{\rm loc}(\R^N)$ with $t>\frac Np$, and let $t'=\frac t{t-1}$, so that $p<pt'<p^*$. By H\"older's inequality and interpolation, for every $\bar\varepsilon>0$,
		\[
		\int_\Omega V[\eta F(u)]^p\,dx\le\|V\|_{L^t(\Omega)}\|\eta F(u)\|^p_{L^{pt'}}\le \|V\|_{L^t(\Omega)}\Big(\bar\varepsilon\|\eta F(u)\|_{L^{p^*}}+\bar\varepsilon^{-\frac{N}{pt-N}}\|\eta F(u)\|_{L^p}\Big)^p.
		\]
	If $V\equiv0$ in $\Omega$, the last term in \eqref{3.4} vanishes. Otherwise, choosing $\bar\varepsilon^p=(2^{p}Cq^{p-1}\|V\|_{L^t(\Omega)})^{-1}$ in \eqref{3.4}, we obtain
	\[
	\left(\int_\Omega|\eta F(u)|^{p^*}\,dx\right)^{\frac p{p^*}}\le Cq^{\frac{p(p-1)t}{pt-N}}\int_\Omega [F(u)]^p\big(H^p(\nabla\eta)+\eta^p\big)\,dx
	\]
	with $C>0$ independent of $q$ and $k$. Letting $k\to\infty$,
	\[
	\|\eta u^q\|_{L^{p^*}(\Omega)}^{1/q}\le \big(Cq^{\frac{p(p-1)t}{pt-N}}\big)^{\frac1{pq}}
	\left(\int_\Omega u^{qp}\big(H^p(\nabla\eta)+\eta^p\big)\,dx\right)^{\frac1{qp}}.
	\]
	We now perform the same Moser iteration as above, with $q=\chi^j$ for all $j\ge1$ and a \emph{fixed} radius $R$ (no smallness is needed now):
	\[
	\|u\|_{L^{p\chi^{j+1}}(\B{x_0}{r_{j+1}})}
	\le
	\big(C\chi^{\frac{jp(p-1)t}{pt-N}}\big)^{\frac1{p\chi^j}}
	\left(\frac{C2^{j+1}}{R}\right)^{\frac1{\chi^j}}
	\|u\|_{L^{p\chi^j}(\B{x_0}{r_j})}.
	\]
	Since $\sum_j j\chi^{-j}<\infty$ and $\sum_j\chi^{-j}<\infty$, we conclude that
	$\sup_j \|u\|_{L^{p\chi^j}(\B{x_0}{r_j})}<\infty$. As $p\chi^j\to\infty$ and $\B{x_0}{R} \subset \B{x_0}{r_j}$, it follows that $u\in L^\infty(\B{x_0}{R})$. Since $x_0$ is arbitrary,
	$u\in L^\infty_{\mathrm{loc}}(\mathbb R^N)$.
	\end{proof}
	Next, we prove a preliminary (non-optimal) decay estimate, which is the starting point for the sharp asymptotics.
	\begin{lem}[Preliminary decay estimate]
		\label{lem3.2}
		Let $u$ be a nonnegative weak solution of \eqref{3.1} with $0\le V\in L^{\frac{N}{p}}(\mathbb R^N).$
		Then there exist constants $\sigma>0$ and $\widehat r\ge p^*$ such that, for every $\bar r\ge \widehat r$, one can find $R_0=R_0(\bar r)>1$ satisfying
		\begin{equation}\label{3.6}
			\|u\|_{L^{\bar r}(\Bc{0}{2R})} \le
			\frac{C}{R^{\frac{N-p}{p}+\sigma}}
			\qquad \text{for all } R>R_0,
		\end{equation}
		where the constant $C>0$ is independent of $\bar r$ and $R$.
		Assume furthermore that $V\in L^t_{\rm loc}(\R^N)$ for some $t>\frac{N}{p}$
		and that there exists $\widetilde R>1$ such that
		\begin{equation}\label{3.7}
			\|V\|_{L^t(\B{x}{1})}\le C
			\qquad \text{for all } H_0(x)>2\widetilde R,
		\end{equation}
		where the constant $C>0$ is independent of $x$. Then there exists a constant $C>0$ such that
		\begin{equation}\label{3.8}
			u(x)\le \frac{C}{1+H_0(x)^{\frac{N-p}{p}+\sigma}}
			\qquad \text{in } \mathbb R^N.
		\end{equation}
	\end{lem}
	\begin{proof}
		Let $q\ge1$, let $R_0>1$ be large, to be fixed later, and let $R>R_1\ge R_0$. Choose a cut-off function $\xi$ of the form \eqref{cutoff} with $\xi\equiv0$ in $\B{0}{R_1}$,
		$\xi\equiv1$ in $\Bc{0}{R}$, $0\le\xi\le1$ and $H(\nabla \xi) \le \frac{2}{R-R_1}$, and take $\eta=\xi^p u^{1+p(q-1)}$ as a test function in \eqref{3.1}. (Strictly speaking, $u^{1+p(q-1)}$ is replaced by $G(u)$ with $F$ as in the proof of Lemma \ref{lem3.1}, and one lets $k\to\infty$ at the end, we omit these routine details.) On the one hand, by H\"older's inequality,
		\begin{equation} \label{3.9}
			\int_{\mathbb R^N} V u^{p-1}\eta\,dx =\int_{\Bc{0}{R_0}} V \xi^p u^{pq}\,dx \le
			\|V\|_{L^{\frac{N}{p}}(\Bc{0}{R_0})}\left(
			\int_{\R^N} |\xi u^q|^{p^*}\,dx
			\right)^{\frac{p}{p^*}}.
		\end{equation}
		On the other hand, by \eqref{struct} and Young's inequality,
		\begin{align*}
			\int_{\mathbb R^N}\langle a(\nabla u), \nabla \eta\rangle\, dx & = (1+p(q-1))\int_{\R^N}\xi^p u^{p(q-1)} H^p(\nabla u)\, dx \\
			&\quad+ p \int_{\R^N}
			\xi^{p-1}u^{1+p(q-1)} H^{p-1}(\nabla u)\langle\nabla H(\nabla u), \nabla\xi\rangle\, dx\\
			&\ge \frac{1+p(q-1)}{2}\int_{\R^N}\xi^p u^{p(q-1)} H^p(\nabla u)\, dx - C\int_{\R^N} u^{pq} H^p(\nabla\xi)\, dx ,
		\end{align*}
		with $C$ independent of $q\ge1$. Since $1+p(q-1)\ge q$ and $H^p(\nabla(\xi u^q))\le 2^{p-1}\big(q^p\xi^pu^{p(q-1)}H^p(\nabla u)+u^{pq}H^p(\nabla\xi)\big)$, we deduce
		\begin{equation}\label{3.11}
			\int_{\mathbb R^N}\langle a(\nabla u), \nabla \eta\rangle\, dx \geq \frac{C_1}{q^{p-1}} \int_{\R^N}H^p(\nabla(\xi u^q))\,dx - C_2 \int_{\R^N} u^{pq} H^p(\nabla\xi)\, dx,
		\end{equation}
		for some $C_1, C_2 >0$ independent of $q$. By \eqref{3.9}, \eqref{3.11} and \eqref{1.3},
		\[
		\Big(\frac{C_1S_H}{q^{p-1}}-\|V\|_{L^{\frac{N}{p}}(\Bc{0}{R_0})}\Big)\left(\int_{\R^N}|\xi u^q|^{p^*}\,dx\right)^{\frac{p}{p^*}}\le C_2\int_{\R^N} u^{pq} H^p(\nabla\xi)\, dx .
		\]
		Fix $\bar q\ge1$. Since $V\in L^{\frac{N}{p}}(\mathbb R^N)$, we may choose $R_0=R_0(\bar q)$ so large that $\|V\|_{L^{\frac{N}{p}}(\Bc{0}{R_0})}\le\frac{C_1S_H}{2\bar q^{p-1}}$. Then, for all $1\le q\le\bar q$,
		\begin{equation} \label{3.12}
			\left(\int_{\R^N}|\xi u^q|^{p^*}\,dx
			\right)^{\frac{p}{p^*}}\le Cq^{p-1}
			\int_{\R^N} u^{pq} H^p(\nabla\xi)\, dx,
		\end{equation}
		and hence, by the properties of $\xi$,
		\[
		\|u\|_{L^{qp^*}(\Bc{0}{R})}\le C^{\frac1q}q^{\frac{p-1}{pq}}
		\Big(\frac2{R-R_1} \Big)^{\frac1q}\|u\|_{L^{pq}(\Bc{0}{R_1})}
		\qquad\text{for } R>R_1\ge R_0 .
		\]
		Let $\chi=\frac{p^*}{p}$ and, for $R>R_0$, $r_j=2R-\frac{2R}{2^j}$, so that $r_1=R$ and $r_{j+1}-r_j=R/2^j$. Taking $R_1=r_j$, $R=r_{j+1}$ and $q=\chi^j$ for $1\le j\le j_0$ (with $\bar q=\chi^{j_0}$), and iterating, we arrive at
		\begin{equation}\label{3.13}
			\|u\|_{L^{p\chi^{j_0+1}}(\Bc{0}{2R})}\le C^{\sum_{k=1}^{j_0}\frac1{\chi^k}} \left(
			2\chi^{\frac{p-1}{p}} \right)^{\sum_{k=1}^{j_0} \frac{k+1}{\chi^k}}R^{-\sum_{k=1}^{j_0} \frac1{\chi^k}}
			\|u\|_{L^{p^*}(\Bc{0}{R})}.
		\end{equation}
		Since $\sum_{k\ge1}k\chi^{-k}<\infty$ and $\sum_{k\ge1}\chi^{-k}=\frac{N-p}{p}$, by \eqref{3.13} and interpolation, for every $\bar r>p^*$ there exists $R_0=R_0(\bar r)>1$ such that
		\begin{equation}\label{3.14}
			\|u\|_{L^{\bar r}(\Bc{0}{2R})}\le \frac{C}{R^{\frac{N-p}{p}-o_{\bar r}(1)}}
			\|u\|_{L^{p^*}(\Bc{0}{R})}\qquad\text{for all } R>R_0,
		\end{equation}
		where $C$ is independent of $\bar r$ and $o_{\bar r}(1)\to0$ as $\bar r\to\infty$.
		
		It remains to estimate $\Phi(R):=\|u\|_{L^{p^*}(\Bc{0}{R})}$.
		Choose a cut-off function $\xi$ with
		$\xi\equiv0$ in $\B{0}{R}$, $\xi\equiv1$ in $\Bc{0}{2R}$,
		$0\le\xi\le1$ and $H(\nabla\xi)\le \frac{2}{R}$, and take $\eta=\xi^p u$, i.e.\ $q=1$. Arguing as in the proof of \eqref{3.12} (for $R\ge R_0(1)$) and using H\"older's inequality together with $|\B{0}{2R}\setminus\B{0}{R}|\le CR^{N}$, we obtain
		\[
		\left(\int_{\mathbb R^N} |\xi u|^{p^*}\,dx
		\right)^{\frac{p}{p^*}}
		\le \frac{C}{R^p}
		\int_{\B{0}{2R}\setminus \B{0}{R}}u^p\,dx
		\le C\left(
		\int_{\B{0}{2R}\setminus\B{0}{R}} u^{p^*}\,dx
		\right)^{\frac p{p^*}}.
		\]
		Therefore
		\[
		\int_{\Bc{0}{2R}}u^{p^*}\,dx
		\le C \int_{\B{0}{2R}\setminus\B{0}{R}}
		u^{p^*}\,dx=C
		\int_{\Bc{0}{R}} u^{p^*}\,dx -C \int_{\Bc{0}{2R}}
		u^{p^*}\,dx,
		\]
		that is, $\Phi(2R)\le\theta\Phi(R)$ for $R\ge R_0(1)$, where $\theta:=\big(\frac{C}{C+1}\big)^{1/p^*}\in(0,1)$. Iterating, $\Phi(2^jR_0(1))\le\theta^j\Phi(R_0(1))$ for $j\in\mathbb N$. For $R\ge2R_0(1)$ choose $j\ge1$ with $2^jR_0(1)\le R<2^{j+1}R_0(1)$; since $\Phi$ is nonincreasing and $j\ge\log_2\frac{R}{2R_0(1)}$, we obtain, with $\sigma_0:=\log_2\frac1\theta>0$,
		\begin{equation}\label{3.16a}
			\Phi(R)\le \frac{C}{R^{\sigma_0}}\qquad \text{for } R\ge 2R_0(1) .
		\end{equation}
		Enlarging $R_0(\bar r)$ if necessary, we may assume $R_0(\bar r)\ge2R_0(1)$. Combining \eqref{3.14} with \eqref{3.16a}, we obtain $\|u\|_{L^{\bar r}(\Bc{0}{2R})}\le C R^{-\frac{N-p}{p}-\sigma_0+o_{\bar r}(1)}$ for all $R>R_0(\bar r)$. Choosing $\widehat r$ so large that $o_{\bar r}(1)<\sigma_0/2$ for $\bar r\ge\widehat r$, and setting $\sigma:=\sigma_0/2$, we obtain \eqref{3.6}.
		
		Assume now \eqref{3.7}. Fix $\bar r\ge\widehat r$ and $x\in\R^N$ with $H_0(x)=4R$, $R>\max\{R_0(\bar r),\widetilde R\}$. Since $u$ is a nonnegative subsolution of $-\Delta_p^Hw=Vw^{p-1}$ in $\B{x}{1}$ and $\|V\|_{L^t(\B{x}{1})}\le C$, Serrin's local boundedness estimate \cite{Serrin} (applicable by \eqref{struct}) gives
		\[
		u(x)\le \sup_{\B{x}{1/2}} u \le \widetilde C
		\|u\|_{L^{\bar r}(\B{x}{1})},
		\]
		with $\widetilde C$ independent of $x$. Since $\B{x}{1} \subset \Bc{0}{2R}$, \eqref{3.6} yields $u(x)\le CR^{-\frac{N-p}{p}-\sigma}=C'H_0(x)^{-\frac{N-p}{p}-\sigma}$. Combining this with Lemma \ref{lem3.1}(ii) on the bounded set $\B{0}{4\max\{R_0(\bar r),\widetilde R\}}$, we obtain \eqref{3.8}.
	\end{proof}
	
	Next, we recall the supersolutions constructed in \cite[Proposition 3.4]{Esposito}.
	\begin{lem}\label{lem3.3}
		Let $C_V>0$ and $\beta>p$. Then there exist constants $0<\varepsilon,\delta<1$ and $R_1>1$, depending only on $N,p,C_V,\beta$, such that
		\[
		v(x)=H_0(x)^{-\frac{N-p}{p-1}}\big(1-\delta H_0(x)^{-\varepsilon}\big)\in D^{1,p}(\Bc{0}{R_1})
		\]
		is a positive supersolution of
		\[
		-\Delta_p^H v=W(x)v^{p-1}
		\qquad\text{in }
		\Bc{0}{R_1},
		\]
		where $W$ is a positive function satisfying
		$W\in L^{\frac{N}{p}}(\Bc{0}{R_1})$
		and $W(x)\ge C_V H_0(x)^{-\beta}$ in $\Bc{0}{R_1}$.
	\end{lem}
	We are now in a position to establish the sharp asymptotic behavior of positive weak solutions of \eqref{3.1}. We first prove the upper bound.
	\begin{lem}
		\label{lem3.5}
		Let $u\in D^{1,p}(\R^N)\cap C(B_{H_0}^c(0,R_V))$ be a nonnegative weak subsolution of $-\Delta_p^Hu=Vu^{p-1}$ in $\Bc{0}{R_V}$, where $0\le V(x)\le C_VH_0(x)^{-\beta}$ in $\Bc{0}{R_V}$ for some $C_V>0$ and $\beta>p$. Then there exists a constant $C=C(N,p,\beta,C_V, R_V)>0$ such that
		\[
		u(x)\le C M H_0(x)^{-\frac{N-p}{p-1}}
		\qquad \text{in } \Bc{0}{R_1},
		\]
		where $R_1\ge R_V$ is given by Lemma \ref{lem3.3} and $M=\operatorname*{ess\,sup}_{\B{0}{2R_1}\setminus\B{0}{R_1}}u$.
	\end{lem}
	\begin{proof}
		Let $v$ and $W$ be as in Lemma \ref{lem3.3}, with $R_1\ge R_V$, so that $W\ge C_VH_0^{-\beta}\ge V$ in $\Bc{0}{R_1}$. For $k>0$ let
		\[
		\widehat v:=\frac{M+k}{\min_{\partial\B{0}{R_1}}v}\,v .
		\]
		Since $a(\lambda\xi)=\lambda^{p-1}a(\xi)$ for $\lambda>0$ (by the homogeneity of $H$ and \ref{P2}), $\widehat v$ is a positive supersolution of $-\Delta_p^Hw=Ww^{p-1}$ in $\Bc{0}{R_1}$, and $u\le M<\widehat v$ on $\partial\B{0}{R_1}$. Then,  $H(\nabla\log\widehat v)\le CH_0^{-1}$, so H\"older's inequality gives
		\begin{align*}
			\frac{1}{R} \int_{\B{0}{2R}\setminus \B{0}{R}}
			u^p H^{p-1}(\nabla\log\widehat v)\,dx
			&\le \frac{C}{R^p} \int_{\B{0}{2R}\setminus \B{0}{R}}u^p\,dx\\
			&\le C\left( \int_{\B{0}{2R}\setminus \B{0}{R}}
			u^{p^*}\,dx
			\right)^{\frac{p}{p^*}}\longrightarrow0
		\end{align*}
		as $R\to\infty$, since $u\in L^{p^*}(\mathbb R^N)$. By Proposition \ref{prop2.ecp} applied in $\Omega=\Bc{0}{R_1}$,
		\[
		u(x)\le \widehat v(x) \le \frac{M+k}{1-\delta}R_1^{\frac{N-p}{p-1}}H_0(x)^{-\frac{N-p}{p-1}},
		\qquad x\in \Bc{0}{R_1},
		\]
		where we used $(1-\delta)H_0^{-\frac{N-p}{p-1}}\le v\le H_0^{-\frac{N-p}{p-1}}$ in $\Bc{0}{R_1}$. Letting $k\to0$ completes the proof.
	\end{proof}
	
		Our next step is the lower bound for positive supersolutions.
	\begin{lem}
		\label{lem3.6}
		Let $R>0$ and let $u\in D^{1,p}(\R^N)\cap C(\R^N\setminus\{0\})$ be positive and satisfy $-\Delta_p^H u \ge 0$ weakly in $\Bc{0}{R/2}$. Then
		\[
		u(x)\ge m R^{\frac{N-p}{p-1}} H_0(x)^{-\frac{N-p}{p-1}} \qquad \text{in } \Bc{0}{R},\qquad m:=\min_{\partial\B{0}{R}}u>0 .
		\]
	\end{lem}
		\begin{proof}
			We first claim that
			\begin{equation}\label{log}
				\int_{\B{0}{2s}\setminus\B{0}{s}}H^p(\nabla\log u)\,dx\le Cs^{N-p}\qquad\text{for all } s\ge R,
			\end{equation}
			with $C$ independent of $s$. Indeed, let $0\le\zeta\in C^\infty_0(\Bc{0}{R/2})$. Since $u$ is positive and continuous, $\eta=\zeta^pu^{1-p}$ is a test function, and $-\Delta_p^Hu\ge0$ gives
			\[
			-(p-1)\int_{\R^N}H^p(\nabla u)\zeta^pu^{-p}\,dx+p\int_{\R^N}H^{p-1}(\nabla u)\langle\nabla H(\nabla u),\nabla\zeta\rangle\zeta^{p-1}u^{1-p}\,dx\ge0 .
			\]
			By \ref{P5} and H\"older's inequality,
			\[
			\int_{\R^N}H^p(\nabla\log u)\zeta^p\,dx\le\frac{p}{p-1}\left(\int_{\R^N}H^p(\nabla\log u)\zeta^p\,dx\right)^{\frac{p-1}{p}}\left(\int_{\R^N}H^p(\nabla\zeta)\,dx\right)^{\frac1p}.
			\]
			Choosing $\zeta$ of the form \eqref{cutoff} with $\zeta\equiv1$ in $\B{0}{2s}\setminus\B{0}{s}$, $\zeta\equiv0$ outside $\B{0}{4s}\setminus\B{0}{s/2}$ and $H(\nabla\zeta)\le\frac2s$, we obtain \eqref{log}.
			
			Now let $w:=mR^{\frac{N-p}{p-1}}H_0^{-\frac{N-p}{p-1}}$. Then $w$ is anisotropic $p$-harmonic in $\R^N\setminus\{0\}$. Moreover, $w\in D^{1,p}(\Bc{0}{R})$ and $w=m\le u$ on $\partial\B{0}{R}$. By H\"older's inequality and \eqref{log}, for $s\ge R$,
			\begin{align*}
				\frac1s\int_{\B{0}{2s}\setminus\B{0}{s}}w^pH^{p-1}(\nabla\log u)\,dx&\le Cs^{-1-\frac{p(N-p)}{p-1}+\frac Np}\left(\int_{\B{0}{2s}\setminus\B{0}{s}}H^p(\nabla\log u)\,dx\right)^{\frac{p-1}{p}}\\
				&\le Cs^{-\frac{N-p}{p-1}}\longrightarrow0
			\end{align*}
			as $s\to\infty$. Applying Proposition \ref{prop2.ecp} in $\Omega=\Bc{0}{R}$ with $V=W=0$, we conclude that $u\ge w$ in $\Bc{0}{R}$.
		\end{proof}

		Finally, we derive the gradient estimates by a scaling argument.
		\begin{lem}\label{lem4.7}
			Let $u\in C^1(\R^N)$ be a positive weak solution of \eqref{3.1} with $0\le V\in L^\infty_{\rm loc}(\R^N)$ and $V(x)\le C_VH_0(x)^{-\beta}$ for $H_0(x)\ge R_V$, where $\beta>p$. Assume that $c_0H_0^{-\frac{N-p}{p-1}}\le u\le C_0H_0^{-\frac{N-p}{p-1}}$ for $H_0(x)\ge R_0$. Then:
			\begin{enumerate}
				\item[(a)] there exists $C>0$ such that $H(\nabla u(x))\le CH_0(x)^{-\frac{N-1}{p-1}}$ for $H_0(x)\ge 4\max\{R_0,R_V\}$;
				\item[(b)] there exist $c>0$ and $R_2>0$ such that $H(\nabla u(x))\ge cH_0(x)^{-\frac{N-1}{p-1}}$ for $H_0(x)\ge R_2$.
			\end{enumerate}
		\end{lem}
		\begin{proof}
			(a) For $R\ge4\max\{R_0,R_V\}$, set $w_R(y):=R^{\frac{N-p}{p-1}}u(Ry)$ for $y\in A:=\{\frac14<H_0(y)<4\}$. For $y\in A$ we have $H_0(Ry)\ge R/4\ge\max\{R_0,R_V\}$, so that $c_04^{-\frac{N-p}{p-1}}\le w_R\le C_04^{\frac{N-p}{p-1}}$ in $A$. Since $\nabla w_R(y)=R^{\frac{N-1}{p-1}}\nabla u(Ry)$, a change of variables gives
			\[
			-\Delta_p^Hw_R=f_R:=R^{p}V(Ry)\,w_R^{p-1}\quad\text{in }A,\qquad 0\le f_R\le C_VR^{p-\beta}H_0(y)^{-\beta}w_R^{p-1}\le C ,
			\]
			with $C$ independent of $R$. By the interior $C^{1,\alpha}$ estimates \cite{DiBenedetto, Tolksdorf} (applicable by \eqref{ellip}), $\|\nabla w_R\|_{C^{\alpha}(A')}\le C$ on $A':=\{\frac12\le H_0(y)\le 2\}$, with $C$ independent of $R$. Taking $y=x/R$ with $H_0(x)=R$, we obtain $H(\nabla u(x))=R^{-\frac{N-1}{p-1}}H(\nabla w_R(y))\le CH_0(x)^{-\frac{N-1}{p-1}}$.
			
			(b) Suppose, by contradiction, that there exist $x_k\in\R^N$ with $R_k:=H_0(x_k)\to\infty$ and
			\[
			R_k^{\frac{N-1}{p-1}}H(\nabla u(x_k))\to0.
			\]
			The argument in (a), applied on every annulus $\{\frac1M<H_0<M\}$, shows that $\{w_{R_k}\}$ is bounded in $C^{1,\alpha}$ on compact subsets of $\R^N\setminus\{0\}$. Hence, up to a subsequence, $w_{R_k}\to w$ in $C^1_{\rm loc}(\R^N\setminus\{0\})$ and $x_k/R_k\to y_0$ with $H_0(y_0)=1$. Since $R_k^pV(R_k\,\cdot)\to0$ locally uniformly in $\R^N\setminus\{0\}$ (recall $\beta>p$), $w$ is a weak solution of $-\Delta_p^Hw=0$ in $\R^N\setminus\{0\}$. Moreover, $c_0H_0^{-\frac{N-p}{p-1}}\le w\le C_0H_0^{-\frac{N-p}{p-1}}$ and, by (a) and \eqref{equiv}, $|\nabla w|\le CH_0^{-\frac{N-1}{p-1}}$ in $\R^N\setminus\{0\}$. By Theorem \ref{thm.class}, $w=\bar cH_0^{-\frac{N-p}{p-1}}$ with $\bar c\ge c_0>0$, so that $H(\nabla w(y_0))=\bar c\,\frac{N-p}{p-1}>0$. On the other hand, $H(\nabla w(y_0))=\lim_kH(\nabla w_{R_k}(x_k/R_k))=\lim_kR_k^{\frac{N-1}{p-1}}H(\nabla u(x_k))=0$, a contradiction.
		\end{proof}
	
	We now apply the preceding estimates to the critical anisotropic Choquard equation \eqref{1.2}.
		\begin{proof}[Proof of Theorem \ref{thm1.2}]
		Let $u\in\D$ be a nonnegative, nontrivial weak solution of \eqref{1.2} and let $V$ be given by \eqref{V}. Then $u$ solves \eqref{3.1} with $0\le V\in L^{N/p}(\R^N)$.
		
		By Lemma \ref{lem3.1}(i) and \eqref{3.6}, $u\in L^r_{\rm loc}(\R^N)$ for all $r<\infty$ and $u\in L^{\bar r}(\Bc{0}{2R})$ for $\bar r\ge\widehat r$ and $R>R_0(\bar r)$; since $u\in L^{p^*}(\R^N)$, interpolation gives $u\in L^{s}(\R^N)$ for all $s\in[p^*,\infty)$. Choose $n\in\big(\frac{2N}{2N-\mu},\frac{N}{N-\mu}\big)$. Then $\p\, n>p^*$, so $u^{\p}\in L^n(\R^N)$, and by \eqref{HLSop}, $\conv{u^{\p}}\in L^{m}(\R^N)$ with $\frac1m=\frac1n+\frac\mu N-1<\frac{\mu}{2N}$, that is, $m>\frac{2N}{\mu}\ge\frac{N}{p}$ (here $\mu\le2p$ is used). Choose $t\in(\frac Np,m)$ so close to $m$ that $k$, defined by $\frac1t=\frac1m+\frac1k$, satisfies $(\p-p)k\ge p^*$. By H\"older's inequality, for every $x\in\R^N$,
		\[
		\|V\|_{L^t(\B{x}{1})}\le\big\|\conv{u^{\p}}\big\|_{L^m(\R^N)}\,\|u\|^{\p-p}_{L^{(\p-p)k}(\R^N)}
		\]
		(if $\p=p$, that is, $\mu=2p$, the last factor is replaced by $|\B{0}{1}|^{\frac1k}$). Hence $V\in L^t_{\rm loc}(\R^N)$ and \eqref{3.7} holds. By Lemma \ref{lem3.1}(ii), Lemma \ref{lem3.2} and Proposition \ref{prop2.reg}(b), $u\in C(\R^N)\cap L^\infty(\R^N)$ and, decreasing $\sigma$ if necessary so that $0<\sigma<\frac{\mu}{2\p}$,
		\begin{equation}\label{decay.pre}
			u(x)\le \frac{C}{1+H_0(x)^{\tau}}\quad\text{in }\R^N,\qquad \tau:=\frac{N-p}{p}+\sigma .
		\end{equation}
		
		Since $u\in L^\infty(\R^N)\cap L^{p^*}(\R^N)$, splitting the integral into $\{H_0(x-y)<1\}$ and $\{H_0(x-y)\ge1\}$ and using H\"older's inequality in the second region, we get
		\[
		\big\|\conv{u^{\p}}\big\|_{L^\infty(\R^N)}\le \|u\|^{\p}_{L^\infty(\R^N)}\int_{\B{0}{1}}H_0^{-\mu}\,dx+\|u\|^{\p}_{L^{p^*}(\R^N)}\Big(\int_{\Bc{0}{1}}H_0^{-2N}\,dx\Big)^{\frac{\mu}{2N}}<\infty .
		\]
		Hence $V\in L^\infty(\R^N)$, and Proposition \ref{prop2.reg}(d), applied with $g=Vu^{p-1}$, gives $u\in C^{1,\alpha}_{\rm loc}(\R^N)$. Moreover, since $\p\frac{N-p}{p}=\frac{2N-\mu}{2}$ and $0<\sigma<\frac{\mu}{2\p}$, we have $N-\mu<\p\tau<N$. By \eqref{decay.pre} and Lemma \ref{lem2.riesz} (with $R=1$),
		\[
		V(x)=\conv{u^{\p}}(x)\,u^{\p-p}(x)\le C H_0(x)^{N-\mu-\p\tau}H_0(x)^{-(\p-p)\tau}=C_VH_0(x)^{-\beta}\qquad\text{for } H_0(x)\ge R_V:=2,
		\]
		where
		\[
		\beta:=(2\p-p)\tau+\mu-N=p+(2\p-p)\sigma>p .
		\]
		
		Since $V\ge0$ and $u\not\equiv0$, $u$ is a nonnegative, nontrivial supersolution of $-\Delta_p^Hw=0$, so $u>0$ in $\R^N$ by Proposition \ref{prop2.reg}(c). Let $R_1\ge R_V$ be given by Lemma \ref{lem3.3}. By Lemma \ref{lem3.5} and Lemma \ref{lem3.6} (with $R=R_1$), there exist $c_1,C_1>0$ such that
		\[
		c_1H_0(x)^{-\frac{N-p}{p-1}}\le u(x)\le C_1H_0(x)^{-\frac{N-p}{p-1}}\qquad\text{in }\Bc{0}{R_1}.
		\]
		Hence Lemma \ref{lem4.7} applies with $R_0$ replaced by $R_1$, and \eqref{1.decay} and \eqref{1.grad} hold in $\Bc{0}{R_0}$ with $R_0:=\max\{4R_1,R_2\}$, where $R_2$ is given by Lemma \ref{lem4.7}(b). This proves Theorem \ref{thm1.2}. Finally, the global bounds stated after Theorem \ref{thm1.2} follow from \eqref{1.decay} and \eqref{1.grad}, since $u$ is positive and continuous and $H(\nabla u)$ is bounded on the compact set $\overline{\B{0}{R_0}}$.
	\end{proof}

\section{Nonlocal Br\'ezis-Nirenberg problem: proof of Theorem \ref{thm1.3}}
\label{sec5}
	In this section we prove Theorem \ref{thm1.3} by the mountain-pass theorem. We first show that Palais-Smale sequences of the energy functional associated with \eqref{1.4} are relatively compact below the level $\frac{N+p-\mu}{p(2N-\mu)}\Sm^{\frac{2N-\mu}{N+p-\mu}}$. Then, using the asymptotic estimates of Theorem \ref{thm1.2} for the extremals of \eqref{1.12}, we show that the mountain-pass level lies below this threshold.
	
	Let $\Omega \subset \R^N$ be a bounded domain, and let $W_0^{1,p}(\Omega)$ be the closure of $C_0^\infty(\Omega)$ with respect to the norm $\|H(\nabla u)\|_{L^p(\Omega)}$. By Proposition \ref{Hardy} and \eqref{1.3},
	\[
	\int_{\Omega}\int_{\Omega}\frac{|u(x)|^{\p}|u(y)|^{\p}}{H_0(x-y)^{\mu}}\,dx\,dy
	\leq C_{N, \mu} \|u\|_{L^{p^*}(\Omega)}^{2\p}
	\leq C \|H(\nabla u)\|_{L^p(\Omega)}^{2\p}\qquad\text{for every } u\in W_0^{1,p}(\Omega).
	\]
	We denote by $\Sm(\Omega)$ the best constant associated with this inequality, that is,
	\begin{equation*}
		\Sm(\Omega) : = \inf \left\{ \|H(\nabla u)\|_{L^p(\Omega)}^p \ :\  u \in W_0^{1,p}(\Omega), \ \int_{\Omega}\int_{\Omega}\frac{|u(x)|^{\p}|u(y)|^{\p}}{H_0(x-y)^{\mu}}\,dx\,dy =1 \right\}.
	\end{equation*}
	Since the double integral and $\|H(\nabla u)\|_{L^p}$ are invariant under translations and under the dilations in \eqref{invariance}, the constant $\Sm(\Omega)$ does not depend on $\Omega$.
	\begin{lem}\label{lem4.1}
		For every open set $\Omega\subset\R^N$, $\Sm(\Omega) = \Sm$.
	\end{lem}
	\begin{proof}
		Every $u\in W_0^{1,p}(\Omega)$, extended by zero, belongs to $\D$ with the same norm and the same double integral. Hence $\Sm\le\Sm(\Omega)$. Conversely, by the density of $C_0^\infty(\R^N)$ in $\D$, the continuity of the double integral on $\D$ and homogeneity, there exist $\varphi_i\in C_0^\infty(\R^N)$ such that
		\[
		\int_{\R^N}\int_{\R^N}\frac{|\varphi_i(x)|^{\p}|\varphi_i(y)|^{\p}}{H_0(x-y)^{\mu}}\,dx\,dy=1\qquad\text{and}\qquad \|H(\nabla\varphi_i)\|^p_{L^p(\R^N)}\to\Sm .
		\]
		Since $\Omega$ is open, there exist $x_0\in\Omega$ and $\tau>0$ such that $\B{x_0}{\tau}\subset\Omega$. Let $\rho_i>0$ be such that $\operatorname{supp}\varphi_i\subset\B{0}{\rho_i}$. With $\sigma_i:=\rho_i/\tau$, consider the translated and dilated functions (see \eqref{invariance})
		\[
		\varphi_i^*(x):=\sigma_i^{\frac{N-p}{p}}\varphi_i\big(\sigma_i(x-x_0)\big).
		\]
		If $\varphi_i^*(x)\neq0$, then $H_0(\sigma_i(x-x_0))<\rho_i$, that is, $H_0(x-x_0)<\tau$. Hence $\varphi_i^*\in C_0^\infty(\B{x_0}{\tau})\subset W_0^{1,p}(\Omega)$, and, by \eqref{invariance},
		\[
		\int_{\R^N}\int_{\R^N}\frac{|\varphi_i^*(x)|^{\p}|\varphi_i^*(y)|^{\p}}{H_0(x-y)^{\mu}}\,dx\,dy=1,\qquad \|H(\nabla\varphi_i^*)\|_{L^p(\Omega)}=\|H(\nabla\varphi_i)\|_{L^p(\R^N)} .
		\]
		Therefore $\Sm(\Omega)\le\|H(\nabla\varphi_i)\|^p_{L^p(\R^N)}\to\Sm$, and so $\Sm(\Omega)\le\Sm$.
	\end{proof}
	To study problem \eqref{1.4} by variational methods, we introduce the energy functional $J_\lambda: W_0^{1,p}(\Omega) \to \R$,
	\[  J_\lambda(u) = \frac{1}{p} \int_\Omega H^p(\nabla u)\, dx - \frac{\lambda}{p} \int_\Omega |u|^p\, dx - \frac{ 1}{2\p} \int_{\Omega}\int_{\Omega}\frac{|u(x)|^{\p}|u(y)|^{\p}}{H_0(x-y)^{\mu}}\,dx\,dy.\]
	By Proposition \ref{Hardy}, $J_\lambda \in C^1(W_0^{1,p}(\Omega), \R)$, and $u$ is a weak solution of \eqref{1.4} if and only if $u$ is a critical point of $J_\lambda$.
	
The following result is needed for the compactness of Palais-Smale sequences.
\begin{lem}
	\label{lem4.2}
	Let $0<\lambda< \lambda_1$. If $\{u_i\}\subset W_0^{1,p}(\Omega)$ is a Palais-Smale sequence for $J_\lambda$, then $\{u_i\}$ is bounded in $W_0^{1,p}(\Omega)$. Moreover, up to a subsequence, $u_i\rightharpoonup u$ in $W_0^{1,p}(\Omega)$, $\nabla u_i\to\nabla u$ a.e.\ in $\Omega$, and $u$ is a weak solution of \eqref{1.4}.
\end{lem}
\begin{proof}
	Since $\{u_i\}$ is a Palais-Smale sequence for $J_\lambda$, there exists $C>0$ such that
	\begin{equation}\label{5.ps}
		|J_\lambda(u_i)|\le C\qquad\text{and}\qquad|\langle J_\lambda'(u_i),u_i\rangle|\le o_i(1)\|H(\nabla u_i)\|_{L^p(\Omega)},
	\end{equation}
	where $o_i(1) \to 0$ as $i \to \infty$. Hence, by the definition of $\lambda_1$,
	\begin{align*}
		C\big(1+o_i(1)\|H(\nabla u_i)\|_{L^p(\Omega)}\big)&\ge J_\lambda(u_i)-\frac1{2\p}\langle J_\lambda'(u_i),u_i\rangle=\frac{N+p-\mu}{p(2N-\mu)}\Big(\|H(\nabla u_i)\|_{L^p(\Omega)}^p-\lambda\|u_i\|^p_{L^p(\Omega)}\Big)\\
		&\ge\frac{N+p-\mu}{p(2N-\mu)}\Big(1-\frac{\lambda}{\lambda_1}\Big)\|H(\nabla u_i)\|_{L^p(\Omega)}^p .
	\end{align*}
	Since $p>1$ and $\lambda<\lambda_1$, $\{u_i\}$ is bounded in $W_0^{1,p}(\Omega)$. Hence, up to a subsequence, $u_i\rightharpoonup u$ in $W_0^{1,p}(\Omega)$, $u_i\to u$ in $L^r(\Omega)$ for $1\le r<p^*$, and $u_i\to u$ a.e.\ in $\Omega$.
	We now show that $\nabla u_i\to\nabla u$ a.e.\ in $\Omega$. For every $\varphi\in W_0^{1,p}(\Omega)$,
	\[
	\int_\Omega H^{p-1}(\nabla u_i)\langle\nabla H(\nabla u_i),\nabla\varphi\rangle\,dx=\int_\Omega\bigg(\lambda|u_i|^{p-2}u_i+\Big(\int_\Omega\frac{|u_i(y)|^{\p}}{H_0(x-y)^{\mu}}\,dy\Big)|u_i|^{\p-2}u_i\bigg)\varphi\,dx+\langle J_\lambda'(u_i),\varphi\rangle .
	\]
	The functions in brackets are bounded in $L^1(\Omega)$, and $J_\lambda'(u_i)\to0$. Since $a(\xi)=H^{p-1}(\xi)\nabla H(\xi)$ is continuous, strictly monotone and satisfies \eqref{struct}, the theorem of Boccardo and Murat \cite[Theorem 2.1]{BoccardoMurat} gives, up to a subsequence, $\nabla u_i\to\nabla u$ a.e.\ in $\Omega$. 
	As $\{a(\nabla u_i)\}$ is bounded in $L^{p'}(\Omega)$ by \eqref{struct} and converges a.e. to $a(\nabla u)$, it follows that $a(\nabla u_i)\rightharpoonup a(\nabla u)$ weakly in $L^{p'}(\Omega)$.

	Finally, fix $\varphi\in C_0^\infty(\Omega)$. Since $J_\lambda'(u_i)\to0$,
	\begin{equation}\label{5.lim}
		\int_\Omega H^{p-1}(\nabla u_i)\langle\nabla H(\nabla u_i),\nabla\varphi\rangle\,dx-\lambda\int_\Omega|u_i|^{p-2}u_i\varphi\,dx-\int_\Omega\Big(\int_\Omega\frac{|u_i(y)|^{\p}}{H_0(x-y)^{\mu}}\,dy\Big)|u_i|^{\p-2}u_i\varphi\,dx=o_i(1).
	\end{equation}
	Since $\{|u_i|^{\p}\}$ is bounded in $L^{\frac{2N}{2N-\mu}}(\Omega)$ and converges a.e. to $|u|^{\p}$, hence $|u_i|^{\p}\rightharpoonup|u|^{\p}$ weakly in $L^{\frac{2N}{2N-\mu}}(\Omega)$. By \eqref{HLSop}, the map $f\mapsto\int_\Omega\frac{f(y)}{H_0(\cdot-y)^{\mu}}\,dy$ is linear and continuous from $L^{\frac{2N}{2N-\mu}}(\Omega)$ to $L^{\frac{2N}{\mu}}(\Omega)$, it follows that
	\[
	\int_\Omega\frac{|u_i(y)|^{\p}}{H_0(\cdot-y)^{\mu}}\,dy\rightharpoonup\int_\Omega\frac{|u(y)|^{\p}}{H_0(\cdot-y)^{\mu}}\,dy\qquad\text{weakly in }L^{\frac{2N}{\mu}}(\Omega).
	\]
	Since $u_i\to u$ in $L^r(\Omega)$ for $r<p^*$, we have $|u_i|^{\p-2}u_i\varphi\to|u|^{\p-2}u\varphi$ strongly in $L^{\frac{2N}{2N-\mu}}(\Omega)$. Hence
	$$\int_\Omega\Big(\int_\Omega\frac{|u_i(y)|^{\p}}{H_0(x-y)^{\mu}}\,dy\Big)|u_i|^{\p-2}u_i\varphi\,dx\to\int_\Omega\Big(\int_\Omega\frac{|u(y)|^{\p}}{H_0(x-y)^{\mu}}\,dy\Big)|u|^{\p-2}u\varphi\,dx .$$ Therefore
	\[
	\int_\Omega H^{p-1}(\nabla u)\langle\nabla H(\nabla u),\nabla\varphi\rangle\,dx=\lambda\int_\Omega|u|^{p-2}u\varphi\,dx+\int_\Omega\Big(\int_\Omega\frac{|u(y)|^{\p}}{H_0(x-y)^{\mu}}\,dy\Big)|u|^{\p-2}u\varphi\,dx
	\]
	for all $\varphi\in C_0^\infty(\Omega)$. Thus $u$ is a weak solution of \eqref{1.4}.
\end{proof}

	The next lemma shows that compactness holds below the level $\frac{N+p-\mu}{p(2N-\mu)}\Sm^{\frac{2N-\mu}{N+p-\mu}}$. For $p=2$ and $H(\xi)=|\xi|$, this level reduces to the threshold of the Euclidean Choquard problem studied in \cite{Gao}.
	\begin{lem}
		\label{lem4.3}
		Let $0<\lambda<\lambda_1$. If $\{u_i\}$ is a Palais-Smale sequence for $J_\lambda$ at a level $c<\frac{N+p-\mu}{p(2N-\mu)}\Sm^{\frac{2N-\mu}{N+p-\mu}}$, then $\{u_i\}$ has a strongly convergent subsequence in $W_0^{1,p}(\Omega)$.
	\end{lem}
	\begin{proof}
		By Lemma \ref{lem4.2}, up to a subsequence, $u_i\rightharpoonup u$ in $W_0^{1,p}(\Omega)$, $u_i\to u$ in $L^p(\Omega)$, $u_i\to u$ and $\nabla u_i\to\nabla u$ a.e.\ in $\Omega$, and $u$ is a weak solution of \eqref{1.4}. Taking $u$ as a test function, we get $\langle J_\lambda'(u),u\rangle=0$, and therefore
		\begin{equation}\label{5.Ju}
			J_\lambda(u)=J_\lambda(u)-\frac1p\langle J_\lambda'(u),u\rangle=\frac{N+p-\mu}{p(2N-\mu)}\int_{\Omega}\int_{\Omega}\frac{|u(x)|^{\p}|u(y)|^{\p}}{H_0(x-y)^{\mu}}\,dx\,dy\ge0 .
		\end{equation}
		Let $v_i:=u_i-u$, so that $v_i\rightharpoonup0$ in $W_0^{1,p}(\Omega)$, $v_i\to0$ in $L^p(\Omega)$, and $v_i\to0$, $\nabla v_i\to0$ a.e.\ in $\Omega$. Since $|H^p(\xi+\zeta)-H^p(\xi)|\le\varepsilon H^p(\xi)+C_\varepsilon H^p(\zeta)$ for all $\xi,\zeta\in\R^N$ and $\varepsilon>0$, the Br\'ezis-Lieb lemma \cite{Brezis.Lieb} gives
		\[
		\|H(\nabla u_i)\|_{L^p(\Omega)}^p=\|H(\nabla v_i)\|_{L^p(\Omega)}^p+\|H(\nabla u)\|_{L^p(\Omega)}^p+o_i(1),
		\]
		and the nonlocal Br\'ezis-Lieb lemma \cite[Lemma 2.4]{Gao}, which holds for the kernel $H_0(x-y)^{-\mu}$, gives
		\[
		\int_{\Omega}\int_{\Omega}\frac{|u_i(x)|^{\p}|u_i(y)|^{\p}}{H_0(x-y)^{\mu}}\,dx\,dy=\int_{\Omega}\int_{\Omega}\frac{|v_i(x)|^{\p}|v_i(y)|^{\p}}{H_0(x-y)^{\mu}}\,dx\,dy+\int_{\Omega}\int_{\Omega}\frac{|u(x)|^{\p}|u(y)|^{\p}}{H_0(x-y)^{\mu}}\,dx\,dy+o_i(1).
		\]
		Since $J_\lambda(u_i)\to c$ and $\|v_i\|_{L^p(\Omega)}\to0$, it follows from \eqref{5.Ju} that
		\begin{equation}\label{5.c}
			\begin{aligned}
				c+o_i(1)&=J_\lambda(u)+\frac1p\|H(\nabla v_i)\|_{L^p(\Omega)}^p-\frac1{2\p}\int_{\Omega}\int_{\Omega}\frac{|v_i(x)|^{\p}|v_i(y)|^{\p}}{H_0(x-y)^{\mu}}\,dx\,dy\\
				&\ge\frac1p\|H(\nabla v_i)\|_{L^p(\Omega)}^p-\frac1{2\p}\int_{\Omega}\int_{\Omega}\frac{|v_i(x)|^{\p}|v_i(y)|^{\p}}{H_0(x-y)^{\mu}}\,dx\,dy.
			\end{aligned}
		\end{equation}
		Moreover, since $\{u_i\}$ is bounded, $\langle J_\lambda'(u_i),u_i\rangle=o_i(1)$, and, using $\langle J_\lambda'(u),u\rangle=0$,
		\begin{align*}
			o_i(1)=\langle J_\lambda'(u_i),u_i\rangle&=\langle J_\lambda'(u),u\rangle+\|H(\nabla v_i)\|_{L^p(\Omega)}^p-\int_{\Omega}\int_{\Omega}\frac{|v_i(x)|^{\p}|v_i(y)|^{\p}}{H_0(x-y)^{\mu}}\,dx\,dy+o_i(1)\\
			&=\|H(\nabla v_i)\|_{L^p(\Omega)}^p-\int_{\Omega}\int_{\Omega}\frac{|v_i(x)|^{\p}|v_i(y)|^{\p}}{H_0(x-y)^{\mu}}\,dx\,dy+o_i(1).
		\end{align*}
		Hence, up to a subsequence, there exists $b\ge0$ such that
		\[
		\|H(\nabla v_i)\|_{L^p(\Omega)}^p\to b\qquad\text{and}\qquad\int_{\Omega}\int_{\Omega}\frac{|v_i(x)|^{\p}|v_i(y)|^{\p}}{H_0(x-y)^{\mu}}\,dx\,dy\to b ,
		\]
		and \eqref{5.c} gives $c\ge\frac{N+p-\mu}{p(2N-\mu)}\,b$. On the other hand, since $v_i\in W_0^{1,p}(\Omega)$, Lemma \ref{lem4.1} gives
		\[
		\Sm\left(\int_{\Omega}\int_{\Omega}\frac{|v_i(x)|^{\p}|v_i(y)|^{\p}}{H_0(x-y)^{\mu}}\,dx\,dy\right)^{\frac{N-p}{2N-\mu}}\le\|H(\nabla v_i)\|_{L^p(\Omega)}^p ,
		\]
		and letting $i\to\infty$ we obtain $\Sm\, b^{\frac{N-p}{2N-\mu}}\le b$. Thus either $b=0$ or $b\ge\Sm^{\frac{2N-\mu}{N+p-\mu}}$. In the latter case, $c\ge\frac{N+p-\mu}{p(2N-\mu)}\Sm^{\frac{2N-\mu}{N+p-\mu}}$, which contradicts our assumption. Therefore $b=0$, that is, $\|H(\nabla( u_i-u))\|_{L^p(\Omega)}\to0$.
	\end{proof}
	
	We next establish the mountain-pass geometry of $J_\lambda$.
	\begin{lem}\label{lem4.6}
		Assume that $\lambda\in(0,\lambda_1)$. Then the functional $J_\lambda$ satisfies the following properties:
		\begin{enumerate}
			\item there exist $\kappa,\rho>0$ such that $J_\lambda(u)\geq \kappa$ for all $u\in W_0^{1,p}(\Omega)$ with $\|H(\nabla u)\|_{L^p(\Omega)}=\rho$;
			\item there exists $e\in W_0^{1,p}(\Omega)$ with
			$\|H(\nabla e)\|_{L^p(\Omega)}>\rho$ and $J_\lambda(e)<0$.
		\end{enumerate}
	\end{lem}
	\begin{proof}
		By the definition of $\lambda_1$ and \eqref{hls},
		\begin{align*}
			J_\lambda(u)
			\geq \frac1p\left(1-\frac{\lambda}{\lambda_1}\right)
			\|H(\nabla u)\|_{L^p(\Omega)}^p
			-\frac{1}{2\p}\Sm^{-\frac{2\p}{p}}\|H(\nabla u)\|_{L^p(\Omega)}^{2\p}.
		\end{align*}
		Since $2\p>p$, there exists $\kappa >0$ such that $J_\lambda(u)\geq \kappa$ whenever
		$\|H(\nabla u)\|_{L^p(\Omega)}=\rho$, provided $\rho>0$ is sufficiently small. This proves (1).
		For (2), take any $u\in W_0^{1,p}(\Omega)\setminus \{0\}$. Then
		\[
		J_\lambda(tu) = \frac{t^p}{p} \left( \|H(\nabla u)\|_{L^p(\Omega)}^p -\lambda\int_\Omega |u|^p\,dx \right) -\frac{t^{2\p}}{2\p}\int_{\Omega}\int_{\Omega}\frac{|u(x)|^{\p}|u(y)|^{\p}}{H_0(x-y)^{\mu}}\,dx\,dy\longrightarrow-\infty\qquad\text{as }t\to\infty,
		\]
		since $2\p>p$ and $\int_{\Omega}\int_{\Omega}\frac{|u(x)|^{\p}|u(y)|^{\p}}{H_0(x-y)^{\mu}}\,dx\,dy>0$. Therefore $e:=tu$ satisfies (2) for $t>0$ large.
	\end{proof}
	
	Let $U$ be a nonnegative extremal for \eqref{1.12}, normalized as in \eqref{EL}, so that $U$ solves \eqref{1.2} and
	\[
	\int_{\R^N} H^p(\nabla U)\, dx = \int_{\R^N}\int_{\R^N}\frac{|U(x)|^{\p}|U(y)|^{\p}}{H_0(x-y)^{\mu}}\,dx\,dy = \Sm^{\frac{2N-\mu}{N+p-\mu}}.
	\]
	By Theorem \ref{thm1.2} and the global bounds stated after it, $U\in C^1(\R^N)$, $U>0$, and there exist $c_1,c_2,R_0>0$ such that
	\begin{equation}\label{4.5}
		c_1H_0(x)^{-\frac{N-p}{p-1}} \leq U(x)\leq c_2H_0(x)^{-\frac{N-p}{p-1}},\qquad H(\nabla U(x))\le c_2H_0(x)^{-\frac{N-1}{p-1}}
		\qquad\text{for }H_0(x)\geq R_0 .
	\end{equation}
	For $\varepsilon>0$, the rescaled functions
	\[
	U_\varepsilon(x) :=\varepsilon^{-\frac{N-p}{p}}
	U\big(x/\varepsilon\big)
	\]
	also solve \eqref{1.2} and, by \eqref{invariance},
	\begin{equation}\label{4.1}
		\int_{\R^N} H^p(\nabla U_\varepsilon)\, dx = \int_{\R^N}\int_{\R^N}\frac{|U_\varepsilon(x)|^{\p}|U_\varepsilon(y)|^{\p}}{H_0(x-y)^{\mu}}\,dx\,dy = \Sm^{\frac{2N-\mu}{N+p-\mu}} .
	\end{equation}
	Since the problem is translation invariant, we may assume that $0\in \Omega$. Choose $\tau>0$ with $\B{0}{\tau}\subset\Omega$, let $\psi(x)=\hat\psi(H_0(x))$ be a cut-off function as in \eqref{cutoff} with $\psi\equiv1$ in $\B{0}{\tau/2}$, $\psi\equiv0$ in $\Bc{0}{\tau}$, $0\le\psi\le1$, and define $u_\varepsilon:=\psi U_\varepsilon\in W_0^{1,p}(\Omega)$.
	
	\begin{lem}\label{lem4.4}
		The following estimates hold as $\varepsilon \to 0$:
		\begin{align}
			& \int_\Omega H^p(\nabla u_\varepsilon)\, dx \le    \Sm^{\frac{2N-\mu}{N+p-\mu}} +  O\big(\varepsilon^{\frac{N-p}{p-1}}\big), \label{4.2} \\
			& \int_{\Omega}\int_{\Omega}\frac{|u_\varepsilon(x)|^{\p}|u_\varepsilon(y)|^{\p}}{H_0(x-y)^{\mu}}\,dx\,dy \geq \Sm^{\frac{2N-\mu}{N+p-\mu}}
			-O\big(\varepsilon^{\frac{2N-\mu}{2(p-1)}}\big), \label{4.3} \\
			& \int_\Omega |u_\varepsilon|^{p}\,dx \geq
			\left\{\begin{aligned}
				&C\varepsilon^p && \text{ if } N>p^2,\\
				&C \varepsilon^p |\ln \varepsilon| + O(\varepsilon^p) && \text{ if } N =p^2,
			\end{aligned}
			\right. \label{4.4}
		\end{align}
		where $C>0$ is independent of $\varepsilon$.
	\end{lem}
	\begin{proof}
		Let $\varepsilon<\tau/(2R_0)$. For $\frac\tau2\le H_0(x)\le\tau$ we have $H_0(x/\varepsilon)\ge R_0$, so by \eqref{4.5},
		\[
		U_\varepsilon(x)\le c_2\,\varepsilon^{-\frac{N-p}{p}+\frac{N-p}{p-1}}H_0(x)^{-\frac{N-p}{p-1}},\qquad
		H(\nabla U_\varepsilon(x))=\varepsilon^{-\frac Np}H(\nabla U)(x/\varepsilon)\le c_2\,\varepsilon^{-\frac Np+\frac{N-1}{p-1}}H_0(x)^{-\frac{N-1}{p-1}} .
		\]
		Since $p\big(\frac{N-p}{p-1}-\frac{N-p}{p}\big)=p\big(\frac{N-1}{p-1}-\frac Np\big)=\frac{N-p}{p-1}$, we get $U_\varepsilon^p+H^p(\nabla U_\varepsilon)\le C\varepsilon^{\frac{N-p}{p-1}}$ in $\{\frac\tau2\le H_0\le\tau\}$. As $u_\varepsilon=U_\varepsilon$ in $\B{0}{\tau/2}$, $u_\varepsilon=0$ outside $\B{0}{\tau}$, and $H(\nabla u_\varepsilon)\le H(\nabla U_\varepsilon)+U_\varepsilon H(\nabla\psi)$, we obtain from \eqref{4.1}
		\[
		\int_\Omega H^p(\nabla u_\varepsilon)\,dx\le\int_{\R^N}H^p(\nabla U_\varepsilon)\,dx+2^{p-1}\int_{\{\frac\tau2\le H_0\le\tau\}}\big(H^p(\nabla U_\varepsilon)+U_\varepsilon^pH^p(\nabla\psi)\big)\,dx\le \Sm^{\frac{2N-\mu}{N+p-\mu}}+C\varepsilon^{\frac{N-p}{p-1}},
		\]
		which is \eqref{4.2}. Next, since the integrand of the double integral is nonnegative and $u_\varepsilon=U_\varepsilon$ in $B:=\B{0}{\tau/2}$,
		\begin{align}
			\int_{\Omega}\int_{\Omega}\frac{|u_\varepsilon(x)|^{\p}|u_\varepsilon(y)|^{\p}}{H_0(x-y)^{\mu}}\,dx\,dy\ge\int_B\int_B\frac{U_\varepsilon(x)^{\p}U_\varepsilon(y)^{\p}}{H_0(x-y)^\mu}\,dx\,dy=\Sm^{\frac{2N-\mu}{N+p-\mu}}-2A-\mathcal B,
			\label{4.7}
		\end{align}
		where we used \eqref{4.1}, $B^c:=\R^N\setminus B$, and
		\[
		A:=\int_{B^c}\int_{B}\frac{U_\varepsilon(x)^{\p}U_\varepsilon(y)^{\p}}{H_0(x-y)^\mu}\,dx\,dy,\qquad \mathcal B:=\int_{B^c}\int_{B^c}\frac{U_\varepsilon(x)^{\p}U_\varepsilon(y)^{\p}}{H_0(x-y)^\mu}\,dx\,dy.
		\]
		By the change of variables $x\mapsto\varepsilon x$, Proposition \ref{Hardy}, \eqref{4.5} and \eqref{polar},
		\[
		A\le C\Big(\int_{\Bc{0}{\tau/(2\varepsilon)}}U^{p^*}\,dx\Big)^{\frac{2N-\mu}{2N}}\|U\|^{\p}_{L^{p^*}}\le C\Big(\int_{\tau/(2\varepsilon)}^\infty r^{N-1-\frac{Np}{p-1}}\,dr\Big)^{\frac{2N-\mu}{2N}}=O\big(\varepsilon^{\frac{N}{p-1}\cdot\frac{2N-\mu}{2N}}\big)=O\big(\varepsilon^{\frac{2N-\mu}{2(p-1)}}\big),
		\]
		and, in the same way, $\mathcal B\le C\Big(\int_{\Bc{0}{\tau/(2\varepsilon)}}U^{p^*}\,dx\Big)^{\frac{2N-\mu}{N}}=O\big(\varepsilon^{\frac{2N-\mu}{p-1}}\big)$. Thus \eqref{4.3} follows from \eqref{4.7}.
		
		Finally, $\int_\Omega|u_\varepsilon|^p\ge\int_BU_\varepsilon^p=\varepsilon^p\int_{\B{0}{\tau/(2\varepsilon)}}U^p\,dx$. If $N>p^2$, this is at least $\varepsilon^p\int_{\B{0}{1}}U^p$ for $\varepsilon<\tau/2$. If $N=p^2$, then $p\,\frac{N-p}{p-1}=N$, and by \eqref{4.5} and \eqref{polar}, for $\varepsilon$ small,
		\[
		\int_{\B{0}{\tau/(2\varepsilon)}}U^p\,dx\ge c\int_{R_0}^{\tau/(2\varepsilon)}\frac{dr}{r}=c\ln\frac{\tau}{2R_0\varepsilon}=c|\ln\varepsilon|+O(1),
		\]
		which gives \eqref{4.4}.
	\end{proof}

\begin{proof}[Proof of Theorem \ref{thm1.3}]
	Let $\lambda \in (0,\lambda_1)$. By Lemma \ref{lem4.6} and the mountain-pass theorem without the Palais-Smale condition (see \cite{Willem}),
	there exists a Palais-Smale sequence $\{u_i\}$ at the minimax level
	\[   c = \inf_{\gamma \in \Gamma} \max_{t\in [0,1]} J_\lambda(\gamma(t)) \ge\kappa>0,\qquad \Gamma:= \{ \gamma \in C([0,1], W_0^{1,p}(\Omega)) : \gamma(0)=0,\ J_\lambda(\gamma(1)) <0 \}.\]
	For $u\in W_0^{1,p}(\Omega) \setminus \{0\}$ define
	\[  \mathcal{Q}_\lambda(u) := \frac{\|H(\nabla u)\|_{L^p(\Omega)}^p
		-\lambda\int_\Omega |u|^p\,dx}{
		\Big(\int_{\Omega}\int_{\Omega}\frac{|u(x)|^{\p}|u(y)|^{\p}}{H_0(x-y)^{\mu}}\,dx\,dy\Big)^{\frac{N-p}{2N-\mu}}}. \]
	Since $\lambda<\lambda_1$, a direct computation shows that
	\begin{equation}\label{maxJ}
		\max_{t\ge 0}J_\lambda(tu)=\frac{N+p-\mu}{p(2N-\mu)}\,\mathcal Q_\lambda(u)^{\frac{2N-\mu}{N+p-\mu}} .
	\end{equation}
	Hence it suffices to find $u\neq0$ with $\mathcal Q_\lambda(u)<\Sm$. Indeed, in that case the path $t\mapsto tTu$, with $T>0$ so large that $J_\lambda(Tu)<0$, belongs to $\Gamma$, and \eqref{maxJ} gives $0<c\le\max_{t\ge0}J_\lambda(tu)<\frac{N+p-\mu}{p(2N-\mu)}\Sm^{\frac{2N-\mu}{N+p-\mu}}$. By Lemma \ref{lem4.3}, the Palais-Smale sequence has a subsequence converging strongly to some $u$, which is a weak solution of \eqref{1.4} by Lemma \ref{lem4.2}, and $u\not\equiv0$ because $J_\lambda(u)=c>0$.
	
	By Lemma \ref{lem4.4}, and since $\frac{2N-\mu}{2(p-1)}\ge\frac{N-p}{p-1}$ (because $\mu\le2p$),
	\[
	\mathcal Q_\lambda(u_\varepsilon)\le\frac{\Sm^{\frac{2N-\mu}{N+p-\mu}}+O(\varepsilon^{\frac{N-p}{p-1}})-\lambda\int_\Omega|u_\varepsilon|^p\,dx}{\Sm^{\frac{N-p}{N+p-\mu}}\big(1-O(\varepsilon^{\frac{2N-\mu}{2(p-1)}})\big)}\le \Sm-\frac{\lambda}{\Sm^{\frac{N-p}{N+p-\mu}}}\int_\Omega|u_\varepsilon|^p\,dx+O(\varepsilon^{\frac{N-p}{p-1}}).
	\]
	\emph{Case $N>p^2$.} Then $\frac{N-p}{p-1}>p$, and \eqref{4.4} gives $\mathcal Q_\lambda(u_\varepsilon)\le\Sm-C\lambda\varepsilon^p+O(\varepsilon^{\frac{N-p}{p-1}})<\Sm$ for $\varepsilon$ small.\\
	\emph{Case $N=p^2$.} Then $\frac{N-p}{p-1}=p$, and $\mathcal Q_\lambda(u_\varepsilon)\le\Sm-C\lambda\varepsilon^p|\ln\varepsilon|+O(\varepsilon^p)<\Sm$ for $\varepsilon$ small.
	
	This proves (i).\\
	\emph{Case $N<p^2$.} We use the first eigenfunction $e_1\in W_0^{1,p}(\Omega)\setminus\{0\}$ of $-\Delta_p^H$ (see \cite{Biagi}), which satisfies $\|H(\nabla e_1)\|_{L^p(\Omega)}^p=\lambda_1\|e_1\|_{L^p(\Omega)}^p$. Let $d_\Omega:=\sup_{x,y\in\Omega}H_0(x-y)<\infty$. Since $H_0(x-y)\le d_\Omega$ in $\Omega\times\Omega$ and $\p\ge p$, H\"older's inequality gives
	\[
	\int_{\Omega}\int_{\Omega}\frac{|e_1(x)|^{\p}|e_1(y)|^{\p}}{H_0(x-y)^{\mu}}\,dx\,dy\ge d_\Omega^{-\mu}\Big(\int_\Omega|e_1|^{\p}\,dx\Big)^2\ge d_\Omega^{-\mu}|\Omega|^{2-\frac{2\p}{p}}\|e_1\|_{L^p(\Omega)}^{2\p}.
	\]
	Since $\frac{N-p}{2N-\mu}=\frac{p}{2\p}$, it follows that
	\[
	\mathcal Q_\lambda(e_1)=\frac{(\lambda_1-\lambda)\|e_1\|^p_{L^p(\Omega)}}{\Big(\int_{\Omega}\int_{\Omega}\frac{|e_1(x)|^{\p}|e_1(y)|^{\p}}{H_0(x-y)^{\mu}}\,dx\,dy\Big)^{\frac{N-p}{2N-\mu}}}\le(\lambda_1-\lambda)\,d_\Omega^{\frac{\mu(N-p)}{2N-\mu}}|\Omega|^{\frac{2p-\mu}{2N-\mu}}<\Sm
	\]
	whenever $\lambda>\lambda_1-\Lambda$, where
	\[
	\Lambda:=\Sm\, d_\Omega^{-\frac{\mu(N-p)}{2N-\mu}}|\Omega|^{-\frac{2p-\mu}{2N-\mu}}>0 .
	\]
	Therefore, with $\lambda^*:=\max\{\frac{\lambda_1}{2},\lambda_1-\Lambda\}\in(0,\lambda_1)$, for every $\lambda\in(\lambda^*,\lambda_1)$ the preceding argument applies with $u=e_1$ and yields a nontrivial weak solution of \eqref{1.4}. This proves (ii).
\end{proof}

\section*{Acknowledgment}
Suman Kanungo acknowledges the financial support received from the Council of Scientific and Industrial Research (CSIR), Government of India, File No. 09/1237(15789)/2022-EMR-I.

\end{document}